\documentclass[11pt,a4paper]{article}
\usepackage[T1]{fontenc}
\usepackage{lmodern,amsmath,amssymb,amsthm,microtype}
\usepackage[inner=23mm,outer=23mm,top=24mm,bottom=25mm,headheight=15pt,headsep=8mm,footskip=12mm]{geometry}
\usepackage{booktabs,tikz}
\usepackage{hyperref}
\definecolor{Ink}{HTML}{142F44}
\definecolor{Sea}{HTML}{09665F}
\definecolor{Copper}{HTML}{A04220}
\definecolor{Muted}{HTML}{465E70}
\definecolor{Pale}{HTML}{E9F4F2}
\hypersetup{colorlinks=true,linkcolor=Sea,urlcolor=Sea,citecolor=Sea,pdfauthor={Yufeng Wang},pdftitle={The critical density of transversal cliques and stability of Nagy's construction},bookmarksnumbered=false}
\allowdisplaybreaks[1]
\newtheorem{theorem}{Theorem}
\newtheorem{lemma}[theorem]{Lemma}
\newtheorem{corollary}[theorem]{Corollary}

\newcommand{\running}{\rightmark}
\makeatletter
\def\ps@paper{\def\@oddhead{\vbox{\hbox to\textwidth{\small\sffamily\color{Muted}Transversal cliques\hfil\color{Sea}\running}\vskip4pt\hrule height .3pt}}\let\@evenhead\@oddhead
\def\@oddfoot{\footnotesize\sffamily\color{Muted}Yufeng Wang\quad / \quad Preprint\hfil{\normalsize\color{Ink}\thepage}}\let\@evenfoot\@oddfoot}
\makeatother
\newcommand{\Needspace}[1]{\par\begingroup\setlength{\dimen0}{#1}\vskip0pt plus \dimen0\penalty-100\vskip0pt plus -\dimen0\vskip\dimen0\penalty9999\vskip-\dimen0\vskip0pt\endgroup}
\newcommand{\topic}[1]{\par\Needspace{5\baselineskip}\vspace{5pt}\noindent{\sffamily\bfseries\large\color{Ink}#1}\par\nobreak\noindent\ignorespaces}
\newcommand{\lead}[1]{\par\smallskip\noindent\textcolor{Sea}{\textbf{#1}}\quad\ignorespaces}
\newtheorem*{explicitbound}{An explicit bound for all orders}
\newcommand{\parthead}[2]{\par\Needspace{12\baselineskip}\vspace{11pt}%
 \refstepcounter{section}\label{group:#1}%
 \pdfbookmark[0]{\thesection. #2}{group-#1}%
 \markboth{#2}{#2}%
 \noindent{\sffamily\bfseries\fontsize{16}{19}\selectfont\color{Ink}\textcolor{Sea}{\thesection}\quad #2\par}%
 \nobreak\vspace{3pt}{\color{Sea}\hrule height .45pt}\nobreak}
\newcommand{\unit}[2]{\par\Needspace{6\baselineskip}\vspace{8pt}%
 \refstepcounter{subsection}\label{sec:#1}%
 \pdfbookmark[1]{\thesubsection. #2}{unit-#1}%
 \noindent{\sffamily\bfseries\large\color{Ink}\textcolor{Sea}{\thesubsection}\quad #2\par}%
 \nobreak\smallskip\noindent\ignorespaces}
\newcommand{\jump}[1]{\ref{sec:#1}}
\DeclareMathSizes{10}{10}{7}{6}
\DeclareMathSizes{9}{9}{7}{6}
\DeclareMathSizes{8}{8}{6}{6}
\DeclareMathSizes{7}{7}{6}{6}
\newcommand{\eps}{\varepsilon}

\newcommand{\dd}{\mathrm d}

\newcommand{\R}{\mathbb R}

\newcommand{\one}{\vec{1}}

\newcommand{\Del}{\mathcal{P}}
\newcommand{\supp}{\operatorname{supp}}

\newcommand{\diag}{\operatorname{diag}}

\newcommand{\kap}{\kappa}

\newcommand{\Ef}{\mathbb E}

\title{The critical density of transversal cliques and stability of Nagy's construction}
\author{Yufeng Wang}
\date{26 December 2026}
\begin{document}
\renewcommand{\labelitemi}{$\bullet$}
\thispagestyle{empty}
\pdfbookmark[0]{Abstract and main results}{start}
\noindent{\small\sffamily\bfseries\color{Sea}EXTREMAL GRAPH THEORY\hfill PREPRINT\quad / \quad 26 DECEMBER 2026}\par
\vspace{6pt}{\color{Sea}\hrule}\vspace{15pt}
\noindent{\bfseries\fontsize{23}{27}\selectfont\color{Ink}The critical density of transversal cliques\\and stability of Nagy's construction\par}
\vspace{9pt}\noindent{\large\bfseries Yufeng Wang}\par
\vspace{14pt}
\noindent\textbf{Abstract.}
Give each class of a finite $r$-partite graph a probability distribution on its vertices. If there is no clique meeting every class, how dense can the sparsest pair of classes be? Write $1-q_r$ for the maximum possible density of this pair, measured by independent draws. Nagy's ordered construction gives $q_r\le p_r$, where $p_2=1$ and $p_r=p_{r-1}(1-p_r)^2$ with $0<p_r<1$ for $r\ge3$. Nagy conjectured equality for every $r$.

We prove that for some constant $C$,
\[
       \frac{1}{q_r}=2r-\frac12\log r+C+o(1),\qquad
       q_r=\frac{1}{2r}+\frac{\log r}{8r^2}+O(r^{-2}).
\]
The reciprocal gap $1/q_r-1/p_r$ is nondecreasing and has a finite limit $\Gamma$. Thus $r^2(p_r-q_r)\to\Gamma/4$, and the conjecture holds at every order if and only if $\Gamma=0$. A selection theorem preserving clique moments also gives the explicit bound $q_r\ge 4r/((r-1)(8r-3))$ for every $r\ge2$.

We also prove stability. Fix $B\ge0$. Suppose the graph has no transversal clique and every pair of classes has missing-edge probability at most $p_r+B/r^2$. We can order the classes and choose a clique along this order, stopping with any $k\ge k_0(B)$ classes left. In each remaining class keep only common neighbours of the chosen vertices and renormalise. At each stopping point we can couple these classes independently to Nagy's order-$k$ construction. The sum over all ordered pairs of distinct classes of the probabilities that adjacency differs is $O_B(\sqrt k)$. One order and one sequence of choices work at every stopping point. For $B>0$ the square-root order is sharp at $k=r$.

\topic{Why the constant matters}
An improvement at one finite order might seem invisible as $r$ grows. Yet adding a class preserves at least the whole gain in reciprocal probability. A single counterexample would therefore change $C$. Conversely, equality at arbitrarily large orders would settle the conjecture at every order.

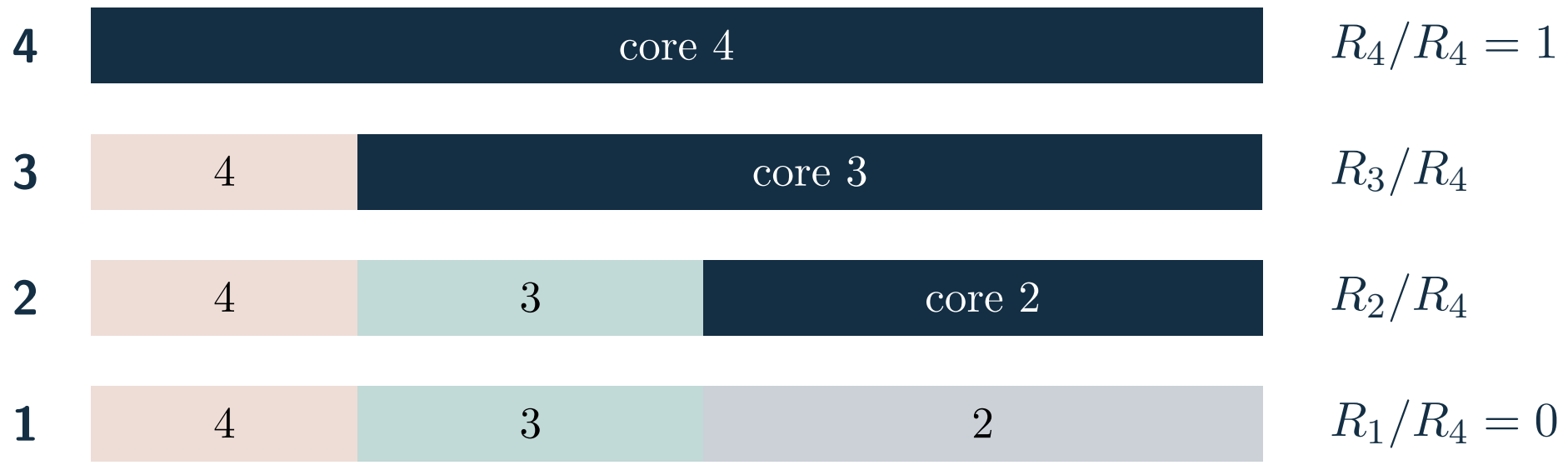
\begin{figure}[htbp]
\begin{center}
\begin{tikzpicture}[x=1cm,y=1cm]
\foreach \i/\Y in {4/3,3/2,2/1,1/0}{
  \node[anchor=east,font=\sffamily\bfseries,text=Ink] at (-.28,\Y+.30) {\i};
  \draw[fill=Pale,draw=white] (0,\Y) rectangle (9.3,\Y+.6);
}
\foreach \Y in {0,1,2}{
 \fill[Copper!18] (0,\Y) rectangle (2.11833,\Y+.60);
 \node at (1.06,\Y+.3) {\small $4$};
}
\foreach \Y in {0,1}{
 \fill[Sea!25] (2.11833,\Y) rectangle (4.86148,\Y+.60);
 \node at (3.49,\Y+.3) {\small $3$};
}
\fill[Ink!22] (4.86148,0) rectangle (9.3,.60);
\node at (7.08,.3) {\small $2$};
\foreach \x/\y/\u in {0/3/4,2.11833/2/3,4.86148/1/2}{
  \fill[Ink] (\x,\y) rectangle (9.30,\y+.6);
  \node[text=white] at ({(\x+9.3)/2},\y+.3) {\small core $\u$};
}
\node[anchor=west,text=Ink] at (9.7,3.3) {$R_4/R_4=1$};
\node[anchor=west,text=Ink] at (9.7,2.3) {$R_3/R_4$};
\node[anchor=west,text=Ink] at (9.7,1.3) {$R_2/R_4$};
\node[anchor=west,text=Ink] at (9.7,.3) {$R_1/R_4=0$};
\end{tikzpicture}
\end{center}
\caption{Nagy's construction for four classes. Width represents probability mass. The right column gives the mass of the dark core. Choosing core $i$ rules out the light cell labelled $i$ in each lower row. The forced choices $4,3,2$ exhaust row $1$. Each conflict has probability $(R_i/R_4)\cdot 1/(R_iR_4)=p_4$.}\label{fig:ordered}
\end{figure}

\topic{Three ways to read the paper}
\lead{The extremal question.}
Start with the four-class example in Figure~\ref{fig:ordered}. For the constant term, go directly from Theorem~\ref{C-log} in Section~\jump{1} to Theorem~\ref{C-gap} in Section~\jump{30}.

\lead{The method.}
Theorem~\ref{C-fibres} in Section~\jump{9} turns a continuous selection problem into a probability law with prescribed moments. Section~\jump{clocks} gives a short application to the leading term. Section~\ref{group:19} explains the logarithm.

\lead{The structure of near-extremisers.}
Theorem~\ref{C-all} in Section~\jump{31} states the simultaneous comparison in the original probabilities. Theorem~\ref{C-sharp} in Section~\jump{45} shows why a square-root error is necessary.

\clearpage
\parthead{1}{The question and the ordered construction}
\unit{1}{How dense can every pair be?}
In a multipartite graph, large density between every pair of classes gives many ways to choose two adjacent vertices. Can these choices be made consistently across all classes? We study the case in which the desired clique uses exactly one vertex from each class. It is convenient to work in the graph of missing pairs.
Let $G$ be a finite simple graph on $V$ with adjacency matrix $A$. Its vertices are partitioned into $r\ge2$ nonempty independent classes $V_i$. Assume that no independent set meets all classes. Such a set would contain an independent transversal (IT).

Give each class a distribution $\mu_i$ positive on its points and extended by zero. The distributions in different classes are sampled independently. The probability of a missing pair between classes $i$ and $j$ is
\[
                         D_{ij}=\mu_i^\top A\mu_j.
\]
An edge of $G$ is a \emph{conflict}. Two points in different classes are compatible when they do not conflict. Thus an IT is a transversal clique of allowed pairs. In the terminology of the density Tur\'an problem \cite{N,CN}, the target is $K_r$. Put
\[
 q_r=\inf_{G,\mu}\max_{i\ne j}D_{ij},\qquad
 d_r=\sup_{G,\mu}\min_{i\ne j}(1-D_{ij})=1-q_r,
\]
where both extrema range over systems with no IT. The number $d_r$ is the critical allowed density. In particular, strictly larger allowed densities on all pairs force a transversal clique.

These extrema are attained. For a point of a given class, record its neighbour masses in the $r-1$ other classes. The vector of incident conflict probabilities is their mean. By Carath\'eodory's theorem we can preserve this mean on at most $r$ points. Doing this successively in the classes preserves every pair probability. Deleting points cannot create an IT. There are now finitely many graphs to consider, and the probability simplices are compact once we allow zero masses and discard them at the end.

Nagy's construction \cite[Construction 5.1]{N} gives $q_r\le p_r$, where $p_2=1$ and $p_r$ is the smaller solution of
\[
                      p_r=p_{r-1}(1-p_r)^2\qquad(r\ge3).
\]
Nagy conjectured equality for every $r$ \cite[Conjecture 5.2]{N}. Narins and Tran also state this conjecture, attributing it to Pfender \cite[Conjecture 6.3]{NT}. For $r=3$ this follows from the triangle theorem of Bondy, Shen, Thomass\'e and Thomassen \cite{BSTT}.

For comparison, the matching polynomial bound of Csikv\'ari and Nagy \cite[Corollary 4.5]{CN} implies $q_r>1/(4(r-2))$ for $r\ge3$ by its maximum degree estimate. The construction in Section~\jump{2} has leading term $1/(2r)$.

\begin{theorem}\label{C-log}
With natural logarithms, as $r\to\infty$,
\[
         q_r=\frac1{2r}+\frac{\log r}{8r^2}
                        +O(r^{-2}).
\]
\end{theorem}

Thus $0\le p_r-q_r=O(r^{-2})$. The logarithm has a simple origin in the construction. Each new class increases the reciprocal conflict probability by slightly less than two. The shortfalls add up to $\tfrac12\log r+O(1)$. Theorem~\ref{C-log} shows that every obstruction incurs this cost, even when no choice is forced.

Two further results measure how far this leaves us from the conjecture. First, the gap in reciprocal probabilities is nondecreasing and converges to a finite nonnegative constant. A strict improvement at one order would persist in this limit (Theorem~\ref{C-gap}). Second, near the threshold we obtain one order of choices that controls the remaining system at every sufficiently large scale (Theorem~\ref{C-all}). For a positive window of width $B/r^2$, the sum of the pairwise disagreement probabilities relative to the construction can be of order $\sqrt r$ even after the best relabelling (Theorem~\ref{C-sharp}).

\unit{2}{The ordered construction}
Take any system on $r-1$ classes with no IT and maximum pair probability $p_{r-1}$. Add a singleton class. In each old class scale the previous distribution by $1-x$ and put mass $x$ on a new point conflicting only with the singleton. A transversal avoiding conflicts must avoid all the new points, so no such transversal exists. The new maximum is $\max\{x,(1-x)^2p_{r-1}\}$. Balancing these two terms gives the recurrence of Section~\jump{1}. Starting with two conflicting singletons makes all pair probabilities equal at every step.

Write $R_j=1/\sqrt{p_j}$ for $j\ge2$ and put $R_1=0$. The recurrence becomes $R_j-1/R_j=R_{j-1}$ for $j\ge2$. In Nagy's construction \cite{N}, number the classes in the order $r,r-1,\ldots,1$ in which choices are forced. Class $j$ has a core of mass $R_j/R_r$ if positive and one label of mass $1/(R_kR_r)$ for each $k>j$. These masses add up to one since $1/R_k=R_k-R_{k-1}$. For $k>j$ join the core in class $k$ to the label bearing its name in class $j$. These are all the conflicts. The successive forced cores, starting at $r$, block the last class. All pair probabilities equal $p_r=1/R_r^2$. For example, when $r=3$ the singleton eliminates mass $p_3$ in each other class. The two remaining points must conflict, giving $(1-p_3)^2=p_3$.

Since $R_j^2-R_{j-1}^2=2-1/R_j^2\ge1$, summing first gives $R_j^2=2(j-1)+O(\log j)$. Substituting this back gives
\[
                   2r-R_r^2=\tfrac12\log r+O(1).
\]
For the lower bound we may therefore suppose
\[
       p=\max_{i\ne j}D_{ij}\le p_r,\qquad L=1/p,\qquad g=2r-L.
\]
We will show $g\ge\tfrac12\log r-O(1)$, with no structural hypothesis on $G$.

\unit{guide}{The selection principle and the proof strategy}
How can we recover an order when no vertex is forced? Varying the probabilities can reveal a useful configuration of conflicts, but it may destroy our bounds on their densities. The next principle resolves this difficulty by preserving the weight of every conflict in expectation.

\Needspace{16\baselineskip}

\lead{The selection principle (Theorem~\ref{C-fibres}).}
Given the original class laws $\mu_i$ and a probability vector $\lambda$ on the classes, write $x(\lambda)=\sum_i\lambda_i\mu_i$. Let $\mathcal C$ be a closed set of pairs $(\lambda,y)$, where $y$ is a probability vector on the vertices. Suppose every continuous choice $\lambda\mapsto y(\lambda)$ that assigns zero mass to classes of zero parameter has its graph meet $\mathcal C$. Then for \emph{one fixed} $\lambda$ there is a finitely supported random $y$ such that almost surely
\[
 (\lambda,y)\in\mathcal C,\qquad \alpha(G[\supp y])\le r,
\]
and for every nonempty clique $K$ of the conflict graph,
\[
             \Ef\prod_{v\in K} y_v=\prod_{v\in K}x_v(\lambda).
\]
Here $\alpha$ denotes the independence number. For example, a conflict $uv$ has expected weight $x_u(\lambda)x_v(\lambda)$ even though its endpoints can have quite different weights in each sample. This simultaneous control is what allows us to sum over edges.

\topic{Where the logarithm enters}
Sections~\ref{group:3} and~\ref{group:9} establish the selection results. With only the estimate on the independence number and a condition on local maxima, Section~\jump{clocks} gives
\[
                        q_r\ge\frac{4r}{(r-1)(8r-3)} .
\]
For the next term we must retain the variation in class masses. In the measure $q=Lx(\lambda)$ write $h_i=q(V_i)$. Section~\ref{group:13} obtains disjoint complete bipartite graphs of conflicts and the budget
\[
              \sum_i h_i=L,\qquad \sum_i h_i^2/L\le g .
\]
In the construction, conflicts go from a core to a label. Orienting the complete bipartite graphs recovers a weighted version of this ordering. Section~\ref{group:19} compares each class score both to its position in the order and to the reciprocal of $h_i/\sqrt L$. Integrating the reciprocal gives $\sum_i h_i^2/L\ge\log\sqrt L-O(1)$. This is the source of the term $\tfrac12\log r$.

\topic{How to interpret stability}
Suppose $p\le p_r+B/r^2$ for a fixed $B\ge0$. Given $0<\epsilon<1/2$, we find an order of the classes and mutually compatible choices down to a bounded remaining size $k_0(B,\epsilon)$. At every cut with $k\ge k_0$ classes left, each remaining class retains at least $(1-\epsilon)R_k/R_r$ of its mass. This is the scale predicted by the construction, since discarding all labels above $k$ leaves exactly $R_k/R_r$ by telescoping.

After normalisation we compare the survivors with the order-$k$ construction by coupling each class to the corresponding template class. In each ordered pair of distinct classes we ask for the probability that the original and template conflict indicators differ. The sum of these probabilities is $O_{B,\epsilon}(\sqrt k)$ for all such cuts. Taking $\epsilon=1/4$ gives the estimate in the abstract. Theorem~\ref{C-all} also bounds the sum of the squared, rescaled errors across dyadic scales.

\topic{Notation}
The symbols $q_r$, $p_r$ and $p$ denote the extremal value, the value of the construction and the maximum for the current system, respectively. From Section~\jump{13} onwards, $q$ without an order subscript denotes an auxiliary measure on vertices. In particular $q_v$ denotes its mass at a vertex $v$. The score $s_v$ and its denominator $\delta_v$ belong to a vertex. The tournament score $d_i$ introduced later belongs to a class. All logarithms are natural.

\parthead{3}{Topological selection}
\unit{3}{A selection problem}
Our first task is to locate a matching whose endpoints can serve as the two sides of prospective complete bipartite graphs. The matching need not work for the original probabilities. We allow the probabilities to vary continuously, and ask for one parameter at which the matching has the required properties.

Throughout this section fix any scale $L>0$. Write $\Del(S)$ for the probability simplex on a finite set $S$, and $\Del_r$ for the class simplex. For $\lambda\in\Del_r$ put $x(\lambda)=\sum_i\lambda_i\mu_i$ and $N=r-1$. A continuous family $y:\Del_r\to\Del(V)$ is admissible if a zero parameter coordinate forces zero mass in that class. Write $D_v(\lambda)=L(Ax(\lambda))_v$. For a distribution $y$ write
\[
      z=Ly,\quad \delta_v=\max\{(Az)_v,1/2\},\quad s_v=z_v/\delta_v,
      \quad \kap=3/4,\quad P=\{v:s_v>\kap\}.
\]
The cutoff at $1/2$ ensures that a substantial score requires substantial mass. For adjacent points $s_us_v\le1$. A high point (one in $P$) cannot have two high neighbours, since that would imply $z_v>\kap(z_u+z_w)>2\kap^2 z_v$.

Call a point medium if $1/2\le s_v\le\kap$. Write $N_G(Q)$ for the union of the open neighbourhoods of a set $Q$. A point is private to $u\in P$ if its only neighbour in $P$ is $u$.

\begin{lemma}\label{C-selection}
Every admissible family has a parameter $\lambda$ at which $y(\lambda)$ has all scores at most one and $P$ induces a perfect matching $M$ with equal scores on mates. Put $a=|M|$ and $d=N-a$. Then $d\ge0$. There is a set $I$ of at least $a+1$ classes containing $\supp\lambda$ and all classes of positive $y$-mass. There exist $Q\subseteq\{v:D_v(\lambda)\le4\}$ and $F\subseteq M$ with
\[
              |Q|\le12d,\qquad |F|\le6d .
\]

Call the points with $D_v(\lambda)<4$ in classes of $I$ that see no medium point and lie outside $N_G(Q)$ qualifying. Each qualifying point sees a member of $P$. For $uv\in M\setminus F$ let $X_u$ consist of $u$ and the qualifying points private to $v$. Define $X_v$ symmetrically. These shores are completely joined.

Call each such join a column. There are no three different columns in which one can select one point from each shore so that the three class pairs form a triangle on three distinct classes and no two selected points from different columns conflict.
\end{lemma}

The test uses the initial $x(\lambda)$ even for a different family $y$. Strict and weak inequalities at four have different roles in taking limits.

\unit{4}{Filling a sphere by independent sets}
For a graph $H$, write $\mathcal I(H)$ for the space of probability vectors on its vertices with independent support. A total dominating set meets the open neighbourhood of every vertex. We recall the connectivity bound (cf.\ \cite{T}) and give the argument for clarity.

\begin{lemma}\label{C-fill}
If $H$ has no total dominating set of size at most $2d$, every map of the boundary of a $d$-ball into $\mathcal I(H)$ extends to the ball.
\end{lemma}
\begin{proof}
First consider a simplicial boundary labelling in which each face has independent labels. We prove by induction on $d$ that it extends over some triangulated piecewise linear ball with the \emph{given} boundary triangulation. This suffices for a continuous map by simplicial approximation and a collar carrying the homotopy to the original map. For $d=0$ we just need a vertex, which exists since the empty graph has the empty total dominating set.

Cone off the sphere and label the new vertex arbitrarily. Call a nonempty face bad if each of its labels sees another label on the face. Take a bad face $\sigma$ of maximum dimension $s\ge1$. The boundary labelling rules out $\sigma\subseteq\partial B^d$. Although proper faces of $\sigma$ may lie in the boundary, its relative interior lies in the interior of the piecewise linear ball. Its link is therefore a piecewise linear sphere of dimension $d-s-1$, with the empty link interpreted as the $(-1)$-sphere. A link vertex with a label adjacent to a label on $\sigma$ would enlarge the bad face by one vertex. Two adjacent labels on a link edge would enlarge it by two. Thus each link face has independent labels avoiding all neighbours of the labels on $\sigma$.

Delete those open neighbourhoods from $H$. The labels on $\sigma$ themselves lie in the deleted set, since each has a neighbour among these labels. The remainder has no total dominating set of size at most $2(d-s)$, since adjoining the labels on $\sigma$ would use at most
\[
                         2(d-s)+s+1\le2d
\]
vertices and dominate all of $H$. By induction the link bounds a labelled ball $B$ with independent faces in the remainder, keeping the link triangulation fixed. Use fresh interior vertices. Subdivide $B$ relative to its boundary by stellar subdivisions of its nonboundary faces in decreasing dimension. Each new vertex takes a label from its carrier face. This preserves independence since repeated labels do not conflict. Every face with only boundary vertices now belongs to $\partial B$. For $s=d$ take a single fresh vertex as $B$.

Replace the closed star $\sigma*\partial B$ by $\partial\sigma*B$, where $*$ denotes join. Both balls have boundary $\partial\sigma*\partial B$. By the subdivision just described, every new face outside this boundary uses a fresh vertex. Hence the replacement meets the retained complex exactly along that boundary. No face using a vertex of $B$ can be bad, since its label has no neighbour on the face. We have removed a largest bad face without adding any of that size. Iteration ends. Every conflicting edge would be bad, so the labels give the required map.
\end{proof}

\unit{5}{Equalities on the parameter simplex}
\noindent\textit{Proof of Lemma~\ref{C-selection}.}
Approximate the scores on the parameter simplex uniformly by continuous piecewise affine functions $t_v$. For example interpolate on a fine triangulation, then add independent tiny constants. They may be chosen so that for every list of $a$ disjoint pairs the equations $t_u=t_v$ cut each simplex in dimension at most its dimension minus $a$. A negative bound means empty intersection. Indeed the differences of the constants range freely in $\R^a$. For an affine map of rank below $a$ avoid its image, and otherwise use the fibre dimension. Only finitely many choices are involved.

Take the error below $1/100$. Points with $t_v>\kap$ have positive mass and induce only edges and isolates, by the calculation of Section~\jump{3} with $0.74$ in place of $\kap$. Give each point weight
\[
       (t_v-\max(\{\kap\}\cup\{t_u:u\sim v\}))_+ .
\]
Call positive recipients peaks. Let $Z$ denote the closed set where all peak weights vanish. On $Z$ the points with $t_v>\kap$ induce a matching with equal scores $t$ on each pair.

Subdivide the triangulation by the comparisons defining the peaks, by $t_v=\kap$, by $t_v=1/2$, and by $D_v(\lambda)=4$. Now $Z$ is a subcomplex. On the relative interior of each cell $\sigma$ of $Z$ the matching $M$ is fixed, so
\[
                           \dim\sigma\le |I|-1-|M|\le N-|M| .
\]
Here $I$ is the parameter support on the open cell. For this cell call a point available if $D_v(\lambda)<4$ and its class parameter is positive. We will use strict inequalities to describe further choices. A choice valid in a face of $\sigma$ will then be valid in $\sigma$ as well.

The difficulty is that two compatible private points can be used to move from one matched endpoint to the other, but this may interfere with a triangle using that edge. We record all the possible moves before choosing any of them.

\unit{6}{An auxiliary graph on the choices}
The three types of objects below correspond to the three possible failures in Lemma~\ref{C-selection}. A single detects an uncovered point, a path a missing edge between two shores, and a triangle a forbidden configuration across three columns.

Fix an ordering of the ends of every edge. The vertices of $H_\sigma$ are the following objects, evaluated on the open cell.
\begin{itemize}
\item A single available point $x$ with $t_w<1/2$ for all $w\sim x$.
\item A path $(u,x,y,v)$ on a matched edge $uv$ with $x,y$ available, distinct from one another and the ends, and satisfying
\[
  x\sim v,\quad y\sim u,\quad x\not\sim y,\qquad
 t_w<1/2\quad
 (w\in (N_G(x)\setminus\{v\})\cup(N_G(y)\setminus\{u\})).
\]
The path is in the independence complex. Its consecutive points are nonadjacent in $G$.
\item A triangle on three different matched edges. On each $uv$ choose representatives for $u$ and $v$. For $u$ take $u$ itself or an available point $x$ outside the high set with
\[
       x\sim v,\qquad t_w<1/2\quad(w\in N_G(x)\setminus\{v\}).
\]
Use the symmetric rule for $v$. Require the representatives on a given edge to conflict. Their three class pairs must form a triangle on three distinct classes. Representatives on different edges must not conflict.
\end{itemize}

The free points of an object are its single point, the interiors of its path, or the representatives other than the matched ends they replace. Two distinct objects are adjacent if their free points have a conflict across them or if they use a common matched edge. We order paths and triangle data canonically to avoid duplicate descriptions.

If $\tau$ is a face of $\sigma$, $H_\tau$ is an induced subgraph of $H_\sigma$. High edges persist, as do the strict tests on neighbours and class parameters. A free point replacing $u$ cannot become high while $u,v$ stay high, since $v$ would have two high neighbours. All other conditions depend only on the labels or on the graph.

\unit{7}{Making the choices continuously}
Suppose that in every cell of $Z$, $H_\sigma$ has no total dominating set of size at most $2\dim\sigma$. Then we can choose continuous probabilities on $Z$, supported, at every point, on mutually compatible objects of its open cell. Indeed extend cell by cell in order of increasing dimension. The boundary map already lands in $\mathcal I(H_\sigma)$ by nesting, so we can apply Lemma~\ref{C-fill}.

In the barycentric subdivision retract a neighbourhood of $Z$ onto $Z$ by retaining and renormalising just the coefficients of subdivision vertices in $Z$. Their faces form a chain in $Z$. A positive class parameter at the retraction is positive at the original point. Restrict the neighbourhood so that each $t_v$ changes by less than $1/8$ under retraction. Multiply the retracted probabilities by a continuous cutoff equal to one on $Z$ and zero off this neighbourhood. If $Z$ is empty take all weights zero.

For paths and triangles multiply further by the product of $(t_w-\kap)_+$ over their matched endpoints at the actual parameter. Thus all objects of positive weight still use high edges, with all free points seeing no high vertex other than their prescribed neighbour, if any. On $Z$ the additional factors are strictly positive for every object in use. The weights need no longer sum to one.

Keep peak weights unless modified below. A single gives its weight to its point. To combine a path of weight $b>0$ with the peaks on its edge, put $D=t_u-t_v$. Before modification the weights there are $D_+$ and $(-D)_+$ because both ends are high. If $|D|\ge b$, leave these weights unchanged. Otherwise replace them by total weight $b$ distributed along
\[
                 v\ \longrightarrow\ y\ \longrightarrow\ x\
                   \longrightarrow\ u .
\]
At $D/b=-1,-1/3,1/3,1$ put all weight at the indicated successive points, interpolating linearly on each interval. At most one path on an edge is active. The change tends uniformly to zero with $b$, so these weights are continuous.

\unit{7a}{Moving three edges together}
Consider an active triangle of weight $b>0$. On each of its three high edges the peak weights are $(t_u-t_v)_+$ and $(t_v-t_u)_+$. Put
\[
                       h_{\triangle}=\max_{uv\text{ in the triangle}}|t_u-t_v|.
\]
No other active object uses any of these edges. Modify their weights as follows.
\begin{itemize}
\item If $h_{\triangle}\ge b$, leave them alone.
\item If $b/2\le h_{\triangle}<b$, transfer the fraction $2(1-h_{\triangle}/b)$ of each peak weight to its representative, leaving the rest in place.
\item If $h_{\triangle}<b/2$, transfer all peak weights to their representatives and add $b/2-h_{\triangle}$ to each of the six representatives.
\end{itemize}
The rules agree at the endpoints of the intervals and change the weights by $O(b)$ even as $b$ vanishes. Until the last case only one side of each matched edge contributes. The peak and its replacement do not conflict, since a replacement sees only the opposite high endpoint on that edge. When $h_{\triangle}<b/2$, every representative is positive and no other recipient on those three edges has positive weight. All three classes of the triangle can be served at once by orienting it cyclically and using the representative at the head of each edge.

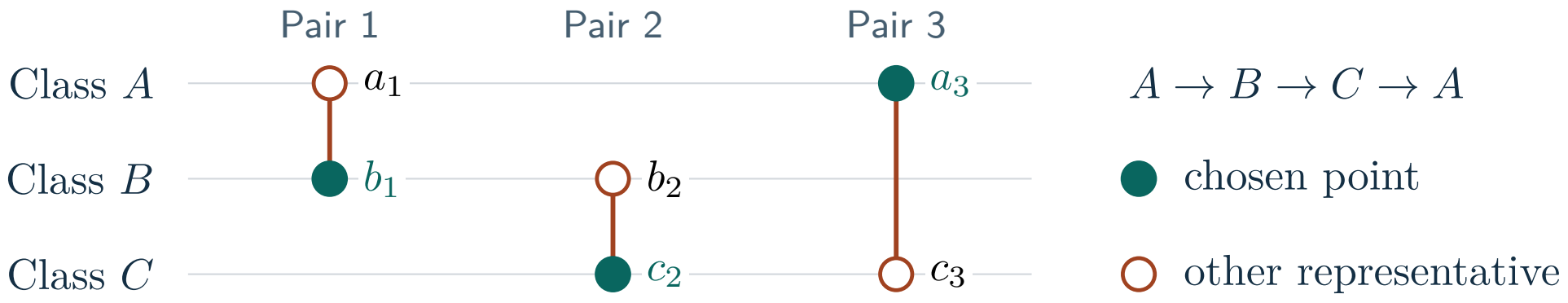
\begin{figure}[ht]
\centering
\begin{tikzpicture}[x=1cm,y=1cm,font=\small]
 \foreach \y/\name in {1.55/A,.775/B,0/C}{
   \draw[Muted!24] (.5,\y)--(7.35,\y);
   \node[anchor=east,text=Ink] at (.36,\y) {Class $\name$};
 }
 \foreach \x/\name in {1.65/1,3.95/2,6.25/3}{
   \node[text=Muted,font=\footnotesize\sffamily] at (\x,2.03) {Pair \name};
 }
 \draw[Copper,line width=1.1pt] (1.65,1.55)--(1.65,.775);
 \draw[Copper,line width=1.1pt] (3.95,.775)--(3.95,0);
 \draw[Copper,line width=1.1pt] (6.25,0)--(6.25,1.55);
 \foreach \x/\y/\name in {1.65/1.55/a_1,3.95/.775/b_2,6.25/0/c_3}{
    \draw[fill=white,draw=Copper,line width=.9pt] (\x,\y) circle (3.7pt);
    \node[anchor=west,fill=white,inner sep=1pt] at (\x+.23,\y) {$\name$};
 }
 \foreach \x/\y/\name in {1.65/.775/b_1,3.95/0/c_2,6.25/1.55/a_3}{
    \fill[Sea] (\x,\y) circle (4.2pt);
    \node[anchor=west,fill=white,text=Sea,inner sep=1pt] at (\x+.23,\y) {$\name$};
 }
 \node[anchor=west,text=Ink] at (8.0,1.55) {$A\to B\to C\to A$};
 \fill[Sea] (8.22,.775) circle (4.2pt);
 \node[anchor=west,text=Ink] at (8.45,.775) {chosen point};
 \draw[fill=white,draw=Copper,line width=.9pt] (8.22,0) circle (3.7pt);
 \node[anchor=west,text=Ink] at (8.45,0) {other representative};
\end{tikzpicture}
\caption{Choosing representatives when $h_{\triangle}<b/2$. Each vertical segment joins a conflicting pair. Direct the class pairs cyclically and take the head of each pair. The three filled points $b_1,c_2,a_3$ are in distinct classes and are mutually compatible by the rule for representatives on different matched edges.}
\label{fig:cycle}
\end{figure}

See Figure~\ref{fig:cycle} for the distinction between giving weight to six points and selecting three of them.

At every parameter all free points in use still belong to classes with positive parameter. A free point sees no high vertex except possibly its prescribed neighbour. Indeed other neighbours had score $t$ below $1/2$ at the retraction and it changed by less than $1/8$. Any high point in use has positive mass in the original family and hence a positive class parameter as well.

These facts apply also if different objects use some of the same classes. They need only be disjoint in the matched edges they use and free of conflicts between their free points.

\unit{8}{Extracting a small dominating set}
Positive total weight persists off $Z$ because each modified positive peak leaves positive weight somewhere. On $Z$ every active triangle has $h_{\triangle}=0$ and some object contributes. Normalised class totals form a face-preserving map $h:\Del_r\to\Del_r$ and hit the uniform vector. Indeed apply Brouwer to the map with coordinates proportional to $(\lambda_i+1/r-h_i(\lambda))_+$. At a fixed point every coordinate is positive, so the normalising sum is one.

At that parameter use the cyclic choices for every triangle with $h_{\triangle}<b/2$. For any multiply served class keep just one choice. In every remaining class take a positive recipient. The latter points are independent since peaks on different high edges are compatible, paths use only consecutive points, and triangles in the other regimes use only one side per edge. They are compatible with the cyclic choices by Section~\jump{7a}. This gives an IT, a contradiction.

Hence some cell has a total dominating set of at most $2d$ objects, $d=N-|M|$. Put all their free points in $Q$ and all their matched edges in $F$. There are at most six free points and three edges per object. A qualifying point with no high neighbour would be an undominated single. Here the use of the open neighbourhood $N_G(Q)$ is deliberate. Even a single in the dominating set must be adjacent to another selected object by total domination. Since a single uses no matched edge, this adjacency forces a conflict with a free point of that object, putting the single in $N_G(Q)$. The free points of the selected paths and triangles each see an endpoint of an edge in $F$. Thus they cannot supply a single with no high neighbour or a point private to an endpoint of a retained edge. A missing join in a retained column would give an undominated path, since neither point in a missing pair can be the matched endpoint. The forbidden configuration of three columns would now give an undominated triangle. In both cases any representative that is a matched endpoint needs no availability test. Only free points must avoid $N_G(Q)$.

Pass to a limit as the approximation error tends to zero, fixing $I,M,Q,F$ along a subsequence. Equal-score pairs can only survive together or drop together. Restrict $F$ to surviving edges. The parameter support stays in $I$, and $D_v(\lambda)\le4$ for $v\in Q$. A limiting qualifying point was eventually available, with the same high neighbours, since it sees no limiting medium point. Thus all three exclusions pass to the limit. Equal scores on mates are at most one by their product bound. This proves Lemma~\ref{C-selection}.\hfill$\square$

The pairs $(\lambda,y)$ satisfying the conclusion, with both class supports in $I$, form a closed set $\mathcal C$. The same finite subsequence argument applies to the actual scores.

\parthead{9}{Preserving clique moments}
\unit{9}{A selection principle with a parameter}
The selection lemma gives a witness somewhere in each admissible family. For counting, we need a distribution of witnesses at a single parameter, with the correct expectations for vertices and edges. We keep all clique moments because their monomials become affine on independent sets, a property used in the descent below.

Throughout this section, let $\mathcal M(y)$ list the monomials $\prod_{v\in C}y_v$ for all nonempty cliques $C$ of $G$.

\begin{theorem}\label{C-fibres}
Let $\mathcal C\subseteq\Del_r\times\Del(V)$ be closed. Suppose the graph of every admissible family meets $\mathcal C$. There are a parameter $\lambda$ and a finitely supported law on distributions $y$ such that
\[
 (\lambda,y)\in\mathcal C,\quad \alpha(G[\supp y])\le r
 \quad\mathrm{a.s.},\qquad \Ef \mathcal M(y)=\mathcal M(x(\lambda)).
\]
Here $\alpha$ is the independence number.
\end{theorem}

Lemma~\ref{C-selection} supplies one such set $\mathcal C$ in Section~\jump{8}. To see the point of fixing the parameter, consider a single edge $uv$. If the parameter varied with the witness, the average of $x_u(\lambda)x_v(\lambda)$ could differ from the product of the averages. The theorem preserves every such product at one parameter.

\topic{Plan of the proof}
If the desired law does not exist, a separating functional gives an energy that is too high on every eligible witness. We lower the energy along a flow. An equilibrium with a large independent set has many expanding directions, so very few starting points can approach it. The key is to count dimensions in the space of \emph{both} parameters and starting points. This lets one small perturbation avoid all the unwanted equilibria at once.

\topic{Separating the fibres}
Put $K_\lambda=\{y:(\lambda,y)\in\mathcal C,\ \alpha(G[\supp y])\le r\}$. Its graph is compact, since positivity on a given independent set is open. By Carath\'eodory's theorem, membership in the convex hull gives a finite law. Suppose the theorem fails. At each parameter, $\mathcal M(x(\lambda))$ lies outside the compact convex hull of $\mathcal M(K_\lambda)$. Choose a linear functional on the monomials strictly smaller at $x(\lambda)$ than on $K_\lambda$. When the fibre is empty take the zero functional.

The strict inequality persists locally by compactness of the graph, with a positive margin. An empty fibre stays empty locally. Take a finite subcover and a smooth partition of unity in the parameter, subordinate to this cover. At a parameter with a nonempty fibre, no chart for an empty fibre contributes. The weighted average $F_\lambda(y)$ of the local functionals is a linear combination of clique monomials with smooth coefficients. There is some $\delta>0$ such that
\begin{equation}\label{C-sep}
         F_\lambda(y)\ge F_\lambda(x(\lambda))+\delta
                       \qquad(y\in K_\lambda).
\end{equation}
If all fibres are empty, take $F_\lambda\equiv0$ and $\delta=1$. Then \eqref{C-sep} holds vacuously. A direction supported on an independent set meets each clique in at most one coordinate. Hence $F_\lambda$ is affine on every such line. We will contradict \eqref{C-sep} by descending from an admissible family close to $x$.

\unit{10}{A descent with finite equilibrium sets}
For small $\eps>0$ choose distinct integers $d_v^*$ between $\eps^{-2}$ and $2\eps^{-2}$, larger than $|V|$. Set
\[
 f_\lambda(y)=F_\lambda(y)-\eps\sum_v (1-y_v)^{d_v^*+1}.
\]
The change in values is at most $\eps |V|$. On any support face with at least two positive coordinates the added Hessian is negative definite on the tangent space at relative interior points. With $f_v=\partial f_\lambda/\partial y_v$ and $\bar f=\sum_v y_v f_v$, use the flow
\[
 \dot\lambda=0,\quad \dot y_v=y_v(\bar f-f_v),\qquad
             \dot f_\lambda=-\sum_v y_v(f_v-\bar f)^2.
\]
It preserves supports at finite times and is complete on the product of simplices. For $d=d_v^*$ each added term contributes at most $\eps$ to $\bar f$ since $(d+1)t(1-t)^d\le1$ for $0\le t\le1$. At $y_v\le\eps^2$ its contribution to $f_v$ is at least $c/\eps$ for an absolute $c>0$. The derivatives of $F_\lambda$ are uniformly bounded. Hence once a coordinate falls below $\eps^2$ it cannot increase.

\topic{Why the exponents differ}
Fix $\lambda$ and a nonempty support. Eliminate the coordinate $v_0$ with smallest exponent by the sum constraint. The equilibrium equations on this face are $f_v=f_{v_0}$ for the other support coordinates. The polynomial $F_\lambda$ has total degree at most $|V|<d_v^*$. Substituting the affine expression for $y_{v_0}$ does not raise total degree, and $d_{v_0}^*<d_v^*$ for $v\ne v_0$. Thus the only term of degree $d_v^*$ in the equation for $v$ is a nonzero multiple of $y_v^{d_v^*}$. Replacing this power in any monomial yields terms of strictly smaller total degree. Induction on that degree expresses every polynomial on the solutions as a combination of the finitely many monomials with each exponent below its respective bound. This implies finitely many solutions, since polynomials interpolate arbitrary values at any finite set of distinct points.

Every trajectory converges forward to an equilibrium. Its limit set is compact, connected by nested tail closures, and invariant. On it $f_\lambda$ is constant, so it consists of equilibria, finite at this fixed parameter.

\unit{11}{Dimensions in the product space}
For a nonempty set $I$ of classes let $V_I=\bigcup_{i\in I}V_i$, $b=|I|-1$, $n=|V_I|-1$. Work in the affine hull of
$\Del(I)\times\Del(V_I)$, of dimension $b+n$. An independent set of size greater than $|I|$ gives more than $b$ independent directions of negative curvature, since the original energy is affine along those directions. We will see that the corresponding initial pairs occupy at most $b+n-(b+1)=n-1$ dimensions. There will be $n$ free perturbation coordinates in Section~\jump{12}.

At an equilibrium $(\lambda,a)$ write $S=\supp a$. Suppose the Hessian of $f_\lambda$ on the tangent space of $\Del(S)$ has $k>b$ negative eigenvalues. On that invariant tangent space the linearised field in the $y$ variables is
\[
             -(\diag(a)-aa^\top)\nabla^2 f_\lambda(a).
\]
Indeed the partial derivatives agree on $S$. The first matrix without the minus sign is positive definite there and annihilates the normal within $\R^S$. Writing $M$ for the positive definite restriction and $H$ for the restricted Hessian, $-MH$ is similar to $-M^{1/2}HM^{1/2}$. By Sylvester's law of inertia there are $k$ positive eigenvalues. Exponentiating gives $k$ expanding eigenvalues of the time-one derivative. They persist in the full derivative since the parameter is fixed and the support face is invariant. Here the coefficients can be taken smooth in an open neighbourhood of the parameter simplex by choosing the partition of unity there. The polynomial vector field in the other variables likewise has a local time-one map on an open neighbourhood of each equilibrium.

\topic{Covering all such basins at once}
Split the ambient space into two real invariant subspaces for the derivative of the time-one map. The expanding subspace contains all generalised eigenspaces for eigenvalues of modulus strictly greater than one, pairing complex conjugates. It has dimension at least $k$. The remaining subspace corresponds to moduli at most one. Choose $1<C<A$ with $A$ below the smallest expanding modulus. By scaling the Jordan chains we may take equivalent norms in which the remaining block has norm at most $C$ and the inverse on the expanding block has norm at most $1/A$.

Take a small open ball in which the nonlinear remainder has Lipschitz constant $\xi$ with $A-\xi>C+\xi$ in the maximum norm. If a difference of two points has expanding component at least as large as the remaining component, this continues after one step, with growth at least $A-\xi$. Two distinct points staying in the ball forever cannot have such a difference, since $A-\xi>1$. Projection to the remaining subspace is therefore injective on this set and has a $1$-Lipschitz inverse in the chosen norm. The set lies on a Lipschitz graph over at most $b+n-k\le n-1$ dimensions.

Take a countable subcover by these balls of all equilibria with $k>b$, allowing $\lambda$ to vary. A trajectory converging to such a point eventually stays in one of the balls. Intersect these graphs with the product of simplices and pull them back by integer times. The inverse time maps are Lipschitz there by smoothness and compactness. Thus all initial pairs converging to these equilibria are covered by countably many Lipschitz images of subsets of $\R^{n-1}$. For $n=0$ there are no such equilibria.

\unit{12}{Choosing one perturbation for all parameters}
Perturb $x(\lambda)$ by factors $\exp(t_v)$ and renormalise to get $x^t(\lambda)$. On the relative interior of $\Del(I)$ its support is $V_I$. Fix $v_0\in V_I$. On pairs with these positive coordinates use the map
\[
 (\lambda,y)\longmapsto
 \left(\log\frac{y_v}{y_{v_0}}-\log\frac{x_v(\lambda)}{x_{v_0}(\lambda)}
                           \right)_{v\in V_I\setminus\{v_0\}} .
\]
It is Lipschitz on a countable exhaustion away from zero coordinates. By Section~\jump{11} the image of the exceptional initial pairs has measure zero in $\R^n$, since Lipschitz images of subsets of $\R^{n-1}$ are null in $\R^n$ for $n\ge1$. On the perturbed graph the image equals $(t_v-t_{v_0})_v$. The linear map to these differences is onto, so the bad $t$ form a null set. There are only finitely many $I$. Take $\eps$ and then a nonexceptional $t$ so small that descent from $x^t(\lambda)$ ensures
\[
                  F_\lambda(y)\le F_\lambda(x(\lambda))+\delta/2
\]
at every subsequent time. Indeed take $2\eps |V|<\delta/4$ and keep the initial change in $F_\lambda$ below $\delta/4$ uniformly.

At each integer time $j$ the evolved family is admissible. Choose a meeting point $(\lambda_j,y_j)$ with $\mathcal C$ and take a subsequential limit $(\lambda_*,y)\in\mathcal C$. Let $a$ be the equilibrium reached from $x^t(\lambda_*)$ at parameter $\lambda_*$. Then
\[
                         \supp y\subseteq\supp a.
\]
This inclusion requires no uniform convergence in the parameter. Indeed any coordinate absent from $a$ falls below any given $\zeta\in(0,\eps^2)$ at some fixed time. By continuity nearby trajectories do too. Section~\jump{10} keeps that coordinate below $\zeta$ up to their selected times.

For an independent set $J\subseteq\supp a$ of size at least two, the Hessian at $a$ is strictly negative on its $|J|-1$ tangent directions by Sections~\jump{9}--\jump{10}. Our perturbation ensures $|J|-1\le|\supp\lambda_*|-1\le r-1$. Thus $y\in K_{\lambda_*}$. The energy inequality at the limit contradicts \eqref{C-sep}. This proves Theorem~\ref{C-fibres}.\hfill$\square$

\topic{Two uses of the selection theorem}
The next section applies Theorem~\ref{C-fibres} twice. In both applications, each sample has small independence number on its support. We will use this fact before averaging. We then average the weights of individual vertices and edges using the moment identities.

\begin{center}
\small
\renewcommand{\arraystretch}{1.22}
\begin{tabular}{@{}lll@{}}
\toprule
\textbf{Argument} & \textbf{Mass scale} & \textbf{Information used in each sample}\\
\midrule
Leading term (\S\jump{clocks}) & $2r-3/4$ & A forest of vertices with high scores\\
Logarithmic term (\S\jump{13} onwards) & $1/p$ & Matched pairs and their private neighbours\\
\bottomrule
\end{tabular}
\end{center}

The two laws may be different. In particular, we do not need a single parameter working for both arguments. Within each application the parameter is fixed, which is precisely what allows us to use the pairwise density bounds.

\clearpage
\parthead{13}{From vertex scores to complete bipartite graphs}
\unit{clocks}{Why the leading constant is one half}
Theorem~\ref{C-fibres} already gives the right leading term. For this short proof, all we need from Section~\ref{group:3} is the general position argument in Section~\jump{5} and the application of Brouwer's theorem in Section~\jump{8}. Recall that $A$ records conflicts and $p$ is the largest pairwise conflict probability.

\begin{explicitbound}
For every $r\ge2$,
\[
                 q_r\ge\frac{4r}{(r-1)(8r-3)}>\frac1{2(r-1)} .
\]
\end{explicitbound}

For example, at $r=4$ this gives $q_4\ge16/87$. The matching polynomial of $K_4$ is $x^4-6x^2+3$, so the bound $1/(3+\sqrt6)$ from \cite[Corollary 4.5]{CN} is slightly smaller.

\topic{A counting inequality}
Allow an arbitrary total mass $\ell>0$. Write $z=\ell y$, $\delta_v=\max\{(Az)_v,1/2\}$ and $s_v=z_v/\delta_v$. Suppose that $s_v\le1$ for all $v$ and that the support of $y$ has independence number at most $r$. Put
\[
 b_v=\frac{s_v}{1+s_v},\qquad b'_v=\frac{z_v}{z_v+(Az)_v}
\]
with $0/0=0$. Give the points in the support independent exponential clocks of rates $z_v$. Keep a point if its clock rings first in its closed neighbourhood. The retained set is independent, and the chance of retaining $v$ is $b'_v$. Thus $\sum_v b_v\le\sum_v b'_v\le r$.

Replacing $(Az)_v$ by $\delta_v$ has a cost. If $\delta_v>(Az)_v$ and $z_v>0$, then $z_v\le \delta_v=1/2$, so
\[
 b'_v-b_v=\frac{z_v(\delta_v-(Az)_v)}{(z_v+(Az)_v)(z_v+\delta_v)}
                  \ge z_v(\delta_v-(Az)_v).
\]
Thus $R_{\rm cut}=\sum_v z_v(\delta_v-(Az)_v)\le r-\sum_v b_v$. Put $T=\sum_v s_v(\delta_v-1)^2$. Expanding the square and using $s_v=(1+s_v)b_v$ gives
\begin{equation}\label{C-clock}
 \begin{aligned}
  2r-2\ell+z^\top Az
    &=2r-\sum_v s_v+T-R_{\rm cut}\\
    &\ge r-\sum_v s_v b_v+T\ge0 .
 \end{aligned}
\end{equation}

Now use a law from Theorem~\ref{C-fibres}. Each edge of $G$ is a two-vertex clique, so $\Ef(y^\top Ay)=x(\lambda)^\top Ax(\lambda)$. Since $\sum_i\lambda_i^2\ge1/r$, we obtain
\begin{equation}\label{C-average}
 \Ef(z^\top Az)=\ell^2\sum_{i\ne j}\lambda_i\lambda_j D_{ij}
                       \le \ell^2p(1-1/r).
\end{equation}
To see the scale, suppose first that $\ell=2r$ and that our law satisfies $s_v\le1$ almost surely. Even the final zero in \eqref{C-clock} then gives
\[
                2r\le\Ef(z^\top Az)\le (2r)^2p(1-1/r),
\]
or $p\ge1/(2(r-1))$. We will improve the zero in \eqref{C-clock} to $3/4$. Two thresholds serve different purposes. We exclude strict local maxima above $1/4$. The vertices with scores above $1/2$ then induce a forest.

\topic{Choosing the scores}
Fix $\ell>0$. For a real vector $t$ on the vertices call $v$ a peak if $t_v>1/4$ and $t_v>t_u$ for every neighbour $u$. Let $\mathcal A$ be the set of vectors with no peak and no $r$ vertex-disjoint edges on each of which the two scores agree. Write $s(z)$ for the vector of scores. We apply Theorem~\ref{C-fibres} with the closed condition
\begin{equation}\label{C-component}
                          s(\ell y)\in\overline{\mathcal A}.
\end{equation}
Indeed, the scores are continuous in $y$ since $\delta_v\ge1/2$.

To see why every admissible family $y(\lambda)$ meets \eqref{C-component}, approximate its scores uniformly by functions $t_v$ in general position as in Section~\jump{5}. An error below $1/4$ ensures that no peak belongs to a class with $\lambda_i=0$. Give each peak weight equal to its excess over the largest of $1/4$ and the scores of its neighbours. If the total weight were everywhere positive, the normalised class totals would give a continuous face-preserving map of the parameter simplex to itself. As in Section~\jump{8}, take a preimage of the uniform vector. One peak per class gives an independent transversal, a contradiction.

At a parameter with no peak, general position rules out $r$ vertex-disjoint tied edges since the simplex has dimension $r-1$. Thus the approximating vector belongs to $\mathcal A$. Let the error tend to zero and take a convergent subsequence of parameters. This proves the claim.

\topic{The forest above one half}
Fix a sample of the resulting law. Write $U=\{v:s_v>1/2\}$ and let $a$ be the number of components of $G[U]$. We record two consequences of \eqref{C-component}.
\begin{itemize}
\item Each component has an edge joining two vertices of maximum score in it, and $a\le r-1$.
\item If $a=r-1$ and the largest score $m$ outside $U$ exceeds $1/4$, some vertex of score $m$ outside $U$ has a neighbour in $U$.
\end{itemize}
To prove both assertions, take $t\in\mathcal A$ tending to $s$. For all sufficiently close approximations, every vertex in $U$ still outranks every vertex outside $U$. A maximiser of $t$ in each component must therefore have a tied neighbour in it. These disjoint ties give the first assertion on passing to a subsequence with fixed edges. In the second assertion the maximum of $t$ outside $U$ is eventually above $1/4$. A vertex attaining it must have a neighbour in $U$, since a further tie outside would give $r$ disjoint ties. Again pass to a subsequence. This argument allows vertices of score exactly $1/2$ outside $U$.

On each edge $uv$ we have $\delta_u\ge z_v$ and $\delta_v\ge z_u$, so $s_us_v\le1$. The tied maxima give $s_v\le1$ everywhere. Also $1/s_v\ge\sum_{u\sim v}z_u/z_v$ for $v\in U$. Each internal edge contributes at least two to the sum of these inequalities over its endpoints. A cycle would give $\sum 1/s_v$ at least twice its length, which is impossible in $U$. Thus $G[U]$ is a forest.

Put $B=\{u:1/4<s_u\le1/2\}$. For a component $C$ write $M_C$ for the sum of $s_u$ over edges from $C$ to vertices $u$ in $B$, counted once per edge. Such an edge $vu$ contributes at least $s_u$ since $z_u=s_u\delta_u\ge s_u z_v$. Accounting also for the $|C|-1$ internal edges gives
\[
                  \sum_{v\in C}(2-1/s_v)\le 2-M_C .
\]
As $2s-1\le 2-1/s$ on $[1/2,1]$ and $b_v\le1/2$, each component contributes at most one to $\sum_v(2s_v-1)_+b_v$. Consequently
\[
                  2\sum_v s_v b_v\le \sum_v b_v+a\le r+a .
\]
If $a\le r-2$, we have gained a full unit in \eqref{C-clock}.

\topic{The maximum number of components}
It remains to show $r-\sum_v s_v b_v\ge3/4$ when $a=r-1$. Each component has at least two vertices. A tree on $k$ vertices contains an independent set of size at least $\lceil k/2\rceil$. Since $\alpha(G[\supp y])\le r$, at most one component has more than two vertices, and it has at most four.

Both cases use the same observation. If the ends of an edge have score $t$ and one end $v$ has another neighbour of score $m$, then $\delta_v\ge(t+m)z_v$. Indeed, the two neighbours have masses at least $tz_v$ and $mz_v$. Thus $t(t+m)\le1$. For $m\ge1/2$ this gives $t\le\theta$, where
\[
              \theta=(\sqrt{17}-1)/4,\qquad
              \theta(\theta+1/2)=1,\qquad \theta>7/9 .
\]

\lead{All components are single edges.}
If every score outside $U$ is at most $1/4$, then
$\sum_v s_v b_v\le r/4+(3/4)\sum_{v\in U}b_v\le r-3/4$.
Otherwise an outside maximiser of score $m$ meets an edge with tied score $t$. Write $\sum s_v b_v=m\sum b_v+\sum(s_v-m)b_v$. Each of the other $r-2$ edges contributes at most $1-m$ to the second sum. Hence
\[
 r-\sum_v s_v b_v\ge 2(1-m)-2(t-m)\frac{t}{1+t}
                    =\frac{2(1-m+t-t^2)}{1+t}.
\]
The last expression decreases in $m$. We have $m\le1/2$ and $t(t+m)\le1$, so we may substitute $m=\min\{1/2,1/t-t\}$. Up to $\theta$ this gives $1-(2t-1)t/(1+t)$, decreasing in $t$. From $\theta$ to $1$ it gives $2t/(1+t)-2(1-t)^2/t$, increasing in $t$. The minimum is therefore $(3\theta-1)/(1+\theta)>3/4$.

\lead{One component has three or four vertices.}
Now $\alpha(G[U])=r$, so every vertex in $B$ has a neighbour in $U$. This is where we use the terms $M_C$ in the forest estimate. To compare scores with $1/4$, put
\[
 F(s)=(4s-1)\frac{s}{1+s}
     =\frac13+K(s)(2-1/s),\qquad K(s)=\frac{s(6s+1)}{3(1+s)}
                     \quad(s>0).
\]
The function $K$ is increasing and $K(1)=7/6$. In the larger component one endpoint of a maximising edge has another neighbour in $U$, so all its scores are at most $\theta$. Here $K(\theta)\le5/6$ since $12\theta^2-3\theta-5=7-9\theta<0$. Thus
\[
 \sum_{v\in C} F(s_v)\le
 \begin{cases}
   2/3+(7/6)(2-M_C) & \text{on a single edge},\\
   4/3+(5/6)(2-M_C) & \text{on the larger component}.
 \end{cases}
\]
Both bounds are at most $3-5M_C/6$. Each $u\in B$ contributes at most $2s_u/3$ and is counted at least once in $\sum_C M_C$. All remaining vertices outside $U$ contribute at most zero, with $F(0)=0$. We conclude that
\[
          4\sum_v s_v b_v=\sum_v b_v+\sum_v F(s_v)\le r+3(r-1),
\]
as required.

\lead{Choosing the scale.}
Take $\ell=2r-3/4$. In every sample \eqref{C-clock} gives $z^\top Az\ge2\ell-2r+3/4=\ell$. Taking expectations and using \eqref{C-average} gives $p\ge r/((r-1)\ell)$. Taking the infimum over systems with no IT proves the bound.\hfill$\square$

\unit{13}{Keeping the error terms}
We return to $L=1/p$ and the threshold $\kappa=3/4$. To find the logarithm we need to keep the class masses in \eqref{C-average}. Their second moment will account for the entire logarithmic correction.

Apply Theorem~\ref{C-fibres} with the closed set of Section~\jump{8}. Use the resulting law and set
\[
 h=L\lambda,\quad q=Lx(\lambda),\quad z=Ly,\quad
 \Ef z=q,\quad \Ef z_uz_v=q_uq_v\quad(uv\in E(G)).
\]
With the notation of Section~\jump{clocks} evaluated at $\ell=L$, put $a=|M|$ and
\[
 e=2r-\sum_v s_v=2\Big(r-\sum_v b_v\Big)+\sum_v(1-s_v)b_v.
\]
Since $R_{\rm cut}\le e/2$, the identity in \eqref{C-clock} gives
\[
                         e/2+T\le 2r-2L+z^\top Az.
\]
On taking expectations, use $\Ef(z^\top Az)=q^\top Aq=\sum_{i\ne j}h_ih_j D_{ij}$ and $pL^2=L$. This yields
\begin{equation}\label{C-budget}
 \Ef(e/2+T)+p\sum_i h_i^2+
          \sum_{i\ne j}h_ih_j(p-D_{ij})\le g .
\end{equation}
In particular $g\ge L/r$, so $g=2r-L\ge2r/(r+1)>1$.

Since $s=(1+\kap)b+(s-\kap)b$ and $b\le1/2$, summation gives $r-a\le e/(1-\kap)$. Also $\|s-1_P\|_1=O(e)$ by the last sum defining $e$, separately above and below the cutoff $\kap$.

Put $\rho=g-p\sum_i h_i^2$. Thus $\Ef(e+T)=O(\rho)$ and
$q^\top Aq\le L-p\sum_i h_i^2=L-g+\rho$.

\unit{14}{Edge probabilities and class weights}
For nonnegative arrays put $H^2(c,d)=\sum(\sqrt c-\sqrt d)^2$. This decreases under grouping and is jointly convex by Cauchy's inequality. Write $m_v=\Pr(v\in P)$ and $m_{uv}=\Pr(uv\in M)$ on ordered edges. We have
\begin{equation}\label{C-hell}
 H^2(m_{\rm vertex},q)+H^2(m_{\rm edge},(q_uq_v)_{uv})=O(\rho).
\end{equation}
Indeed $H^2(z,s)\le T$ and $H^2(s,1_P)\le\|s-1_P\|_1$. On a matched edge $\sqrt{z_u z_v}$ lies between $z_u$ and $z_v$, and
\[
           \sum_{v\in P}(z_v-1)^2\le 2T+2\|s-1_P\|_1 .
\]
Edges outside $M$ have an endpoint outside $P$, and their ordered product sum is at most $2\sum_{v\notin P}s_v \delta_v^2=O(T+e)$. Apply convexity and Section~\jump{13}. Also $m_v\le(8/3)q_v$ since endpoints have $z_v>3/8$ and $\Ef z_v=q_v$.

Group the edge arrays by first endpoint. The two sums at $v$ are $m_v$ and $q_v(Aq)_v$. Apply the triangle inequality with the vertex estimate to get
\begin{equation}\label{C-deg}
             \sum_v q_v(1-\sqrt{(Aq)_v})^2=O(\rho).
\end{equation}
For later use put $D'_v=(Aq)_v$. From \eqref{C-deg}, the mass $\sum q_v=L$ and $\sum q_vD'_v\le L$ we obtain
\begin{equation}\label{C-dev}
   \sum_v q_v|D'_v-1|=O(\sqrt{r\rho}),\qquad
   \sum_{D'_v>4} q_v D'_v=O(\rho).
\end{equation}
Use Cauchy's inequality on $|\sqrt{D'_v}-1|(\sqrt{D'_v}+1)$ for the first estimate. For the second, the square in \eqref{C-deg} is at least $D'_v/4$ on this tail. Here and below, ordered sums count each conflict twice.

\unit{15}{Signed counts of neighbours}
Let $n_v=|N_G(v)\cap P|$, so $\Ef n=Am$ for the vector $m$ of endpoint probabilities. Write $D'=Aq$ and $\Delta=m-q$. From \eqref{C-hell} and $m_v\le(8/3)q_v$,
\[
      \sum_{q_v>0}\Delta_v^2/q_v=O(\rho),\qquad
                       \sum_v\Delta_v=2\Ef a-L=g-O(\rho).
\]
On $D'\le4$ we have $\sum q_v(D'_v-1)^2=O(\rho)$ by \eqref{C-deg}. On the complement use \eqref{C-dev} and $|\Delta_v|\le3q_v$. Thus $\Delta^\top(D'-\one)=O(\rho)$. Using Section~\jump{13} gives
\begin{equation}\label{C-signed}
         \Ef\sum_v q_v(n_v-1)=q^\top Aq-L+\Delta^\top D'\le O(\rho).
\end{equation}

\topic{Paying for a zero count}
Use the qualifying points of Lemma~\ref{C-selection}. We claim
\[
          \Ef\,q(\{v:v\text{ does not qualify}\})=O(\rho).
\]
All classes outside $I$ have zero $q$-mass, since $\supp\lambda\subseteq I$. The degree test of the lemma uses $D_v(\lambda)=D'_v$. The set where $D'_v\ge4$ has mass $O(\rho)$ by \eqref{C-deg}. Crucially,
\[
                     q(N_G(Q))\le4|Q|\le48d
\]
in every outcome. Here $d=r-1-a$ has expectation $O(\rho)$ by Section~\jump{13}.

Medium points number $O(e)$ by the formula for $e$, and each has $z_v\ge1/4$. Their neighbours have expected $q$-mass $O(\rho)$. Indeed each such point of degree $D'_v\le4$ costs at most four, and the expected cost of all others is at most
\[
           4\Ef\sum_{D'_v>4}z_v D'_v=4\sum_{D'_v>4}q_vD'_v=O(\rho).
\]
This proves the claim. Since $n_v=0$ forces failure to qualify, \eqref{C-signed} now implies
\[
                       \Ef\sum_v q_v(n_v-1)_+=O(\rho).
\]

\unit{16}{Extracting the bicliques}
Discard the edges of $F$ in Lemma~\ref{C-selection}. Their endpoints have neighbourhoods of total expected $q$-mass $O(\rho)$. Indeed there are $O(\rho)$ such endpoints in expectation. Count four per endpoint with $D'_v\le4$, and use $m_v\le(8/3)q_v$ and \eqref{C-dev} on the others.

For each retained edge $uv$ let $X_u$ consist of $u$ and all qualifying points private to $v$. Define $X_v$ symmetrically. These shores are completely joined by the lemma and privacy. All shores are disjoint because each matched endpoint is private to its mate. Write $B$ for the union of the joins, $b=|M\setminus F|$ and $U=V\setminus V(B)$. The columns have the triangle exclusion of Lemma~\ref{C-selection}. We have
\[
                    \Ef(r-b)+\Ef q(U)=O(\rho).
\]
Indeed a qualifying omitted point either sees a discarded endpoint or has at least two neighbours in $P$. Use Section~\jump{15} and the discard estimate.

\topic{Controlling large shores}
For each shore $X$ put $x=q(X)$. We first control only excesses above one. Namely
\[
        \Ef\sum_X \frac{(x-1)_+^2}{x}=O(\rho),
\]
with zero contribution for $x=0$. For $X=X_u$ we have $x\le D'_v$ at the mate $v$. Since $(x-1)_+^2/x\le4(\sqrt x-1)_+^2$, the bound follows by summing over possible mates, using $m_v\le(8/3)q_v$ and \eqref{C-deg}.

Fix a single outcome for which the nonnegative sum
\begin{equation}\label{C-choice}
             r-b+q(U)+\sum_X (x-1)_+^2/x
\end{equation}
is $O(\rho)$, possible by averaging. All further estimates for this $B$ are deterministic. We cannot yet assume that a shore has mass close to one from below.

\unit{17}{Bounding the entire residual mass}
Let $A'=A-A_B$ and $R_{\rm res}=q^\top A'q$. For each shore $X$ with opposite shore $Y$ put $x=q(X)$ and $y=q(Y)$. For $v\in X$,
\[
 (1-y)_+\le(1-D'_v)_++\min(1,(A'q)_v).
\]
Squaring and summing gives
\begin{equation}\label{C-shortage}
      \sum_X x(1-y)_+^2
           \le 8\sum_v q_v(1-\sqrt{D'_v})^2+2R_{\rm res}=O(\rho)+2R_{\rm res}.
\end{equation}
Here each shore appears as $X$ once. In the next sum count each biclique only once and write
\[
     P_+=\sum_{XY}\big((1-x)(1-y)\big)_+,\qquad
     P_-=\sum_{XY}\big(-(1-x)(1-y)\big)_+.
\]
For a negative product orient the pair so $x>1>y$. Then
\[
             (x-1)(1-y)\le
                4\,\frac{(x-1)^2}{x}+\frac{x(1-y)^2}{16}.
\]
Thus \eqref{C-choice} and \eqref{C-shortage} give $P_-\le O(\rho)+R_{\rm res}/8$.

\topic{The cancellation}
The total $q$-mass on the shores is $L-q(U)$. Consequently
\[
 q^\top A_Bq=2\sum_{XY}xy
        =2(L-q(U))-2b+2P_+-2P_- .
\]
Since $q^\top Aq\le L-g+\rho$ and $2b-L\le g$, we obtain
\[
           R_{\rm res}+2P_+\le \rho+2q(U)+2P_-\le O(\rho)+R_{\rm res}/4 .
\]
Hence $R_{\rm res}+P_+=O(\rho)$. This bounds the residual conflicts even at omitted vertices. In particular there can be only $O(\rho)$ columns with both masses below $1/2$, since each contributes more than $1/4$ to $P_+$.

\unit{18}{Almost all columns have two substantial shores}
The excess estimate in \eqref{C-choice} bounds $\sum_X(\sqrt x-1)_+^2$. For a shore of mass $y<1$ whose opposite has mass $x\ge1/2$, use
\[
                  (1-\sqrt y)^2\le2x(1-y)^2
\]
and \eqref{C-shortage}. For $x<1/2$ and $1/2\le y<1$, use $(1-\sqrt y)^2\le1\le8y(1-x)^2$ instead. The remaining pairs were counted at the end of Section~\jump{17}. This proves
\[
                      \sum_X(1-\sqrt{x})^2=O(\rho).
\]

Discard every column with a shore of mass outside $[1/2,2]$. This costs $O(\rho)$ columns and $O(\rho)$ total mass. Indeed, outside that interval $(1-\sqrt x)^2$ bounds a fixed positive multiple of $1+x$, and any opposite shore inside the interval costs at most two. The removed ordered edge mass is also $O(\rho)$ by \eqref{C-dev}, summing $q_vD'_v$ on the removed vertices.

\topic{The data used below}
Keep the letter $B$ for the remaining union of columns and put $A'=A-A_B$. We have $r-O(\rho)$ columns, at most $r$, with
\begin{equation}\label{C-usable}
 q^\top A'q=O(\rho),\qquad 1/2\le q(X)\le2,\qquad
                    \sum_X(q(X)-1)^2=O(\rho).
\end{equation}
In three distinct columns, any representatives forming a triangle of classes must have a conflict between different columns. Such a conflict belongs to $A'$.

Drop classes of zero weight from the following probability calculations. Put
\[
           a_i=h_i/\sqrt L,\qquad F=\sum_i a_i=\sqrt L .
\]
The letter $F$ is now a number. By \eqref{C-budget} and the pair bound,
\begin{equation}\label{C-capacity}
 \sum_i a_i^2\le g,\qquad
 (q|_{V_i})^{\top} A(q|_{V_j})\le a_i a_j,\qquad
                      L-q^\top Aq\le g .
\end{equation}
We will show $\sum_i a_i^2\ge\log F-O(1)$ and $\rho=O(1)$. The sum over distinct classes of the unused capacities $a_i a_j-(q|_{V_i})^\top A(q|_{V_j})$ is at most $\rho$ by \eqref{C-budget}.

\parthead{19}{The weighted tournament}
\unit{19}{From columns to a weighted tournament}
An ideal column would contain the core of a single class on one side and labels naming that class on the other. We do not yet have this structure. We can, however, orient each column so that every class contributes only a limited mass to the receiving side. Splitting the unaccounted mass equally between the two directions will then give a weighted tournament.

For column $c$ name the shores $X_c,Y_c$ and write
\[
 u_{ic}=q(X_c\cap V_i),\quad v_{ic}=q(Y_c\cap V_i),\quad
 x_c=\sum_i u_{ic},\quad y_c=\sum_i v_{ic}.
\]
By \eqref{C-capacity}, $u_{ic}v_{jc}\le a_i a_j$. We may therefore name the sides so that $v_{jc}\le a_j$ for every $j$. Indeed, if a cell on one shore exceeds its class bound, all cells on the opposite shore obey theirs. Orient the column from $X_c$ to $Y_c$.

For class labels $i,j$ define
\[
 b_{ij}=\sum_c u_{ic}v_{jc},\quad
 m_{ij}=1-\frac{b_{ij}+b_{ji}}{a_i a_j},\qquad
 t_{ij}=\frac{b_{ij}}{a_i a_j}+\frac{m_{ij}}2 .
\]
Here $m_{ij}\ge0$ and $t_{ij}+t_{ji}=1$. Include $m_{ii}=1$, $t_{ii}=1/2$. Then
\begin{equation}\label{C-holes}
                   \sum_{i\ne j}a_i a_j m_{ij}=L-\sum_i a_i^2-q^\top A_Bq=O(\rho).
\end{equation}

\topic{Sampling a directed edge}
Given $i,j$, with probability $m_{ij}$ use a dummy edge oriented by a fair coin. The remaining probability is allocated to conflicts of $B$ with endpoints $z\in V_i$ and $w\in V_j$, giving each such pair unconditional probability $q_zq_w/(a_i a_j)$. Use the direction of its column. Thus $t_{ij}$ is the probability that $i$ beats $j$. Define
\[
                       d_i=\sum_j a_j t_{ij}.
\]
These scores are indexed by classes, distinct from the vertex quantities in Section~\jump{3}. The choice of direction ensures
\begin{equation}\label{C-cell}
           v_{ic}\le a_i,\qquad u_{ic}y_c\le a_i d_i,
                \qquad u_{ic}\le2a_i d_i.
\end{equation}
\topic{Accounting for large class masses}
Put
\[
   \zeta=\sum_i\left(a_i^2-\frac{a_i}{1+d_i}\right)_+,\qquad J=1+\rho+\zeta .
\]
Call a class heavy if $a_i>2/(1+d_i)$. Then $\sum_{\rm heavy}a_i^2\le 2\zeta$ and $\max_i a_i\le 2\sqrt J$. For now we allow errors polynomial in $J$. We will recover $\zeta$ as a positive term and prove $J=O(1)$.

\topic{Two comparisons to keep in mind}
We want to compare $\sum_i a_i^2$ with a logarithm. A useful intermediate expression is the shifted reciprocal sum
\[
                  \sum_i\frac{a_i}{H+d_i},\qquad H\ge1.
\]
If each class owned one entire first shore of mass one and its opposite shore also had mass one, then $a_i d_i\ge1$ by \eqref{C-cell}. The reciprocal sum would be at most $\sum_i a_i^2$. Sections~\jump{24}--\jump{26} bound the loss when a first shore is split among several classes.

For the other comparison, imagine the classes laid end to end in score order, with lengths $a_i$. If the score at position $s$ were exactly $s$, the same sum would be $\int_0^F(H+s)^{-1}\,\dd s$. Sections~\jump{20}--\jump{23} control directed triangles, and Section~\jump{27} converts that control into a bound on the distance from the ideal scores. Section~\jump{28} then chooses $H$ to make both errors bounded.

\unit{20}{Triangles and scores}
Take three labelled positions with class indices $i,j,k$, allowing repetitions. Sample their edges independently conditional on these indices. An edge between two positions of the same class is a dummy, with a fair orientation. Let $C_{ijk}$ be the probability of a directed cycle and $B_{ijk}$ that of three distinct real columns. Every cycle without a dummy uses three distinct columns. Indeed at a position incident with two real edges of the same column the class lies on just one shore, so both edges point in or both point out.

Use the decreasing weight $w_{ijk}=(1+\max(d_i,d_j,d_k))^{-1}$ and write
\[
 \mathcal T=\sum_{i,j,k} a_i a_j a_k w_{ijk} C_{ijk},
 \qquad
 \mathcal E=\sum_{i,j,k} a_i a_j a_k w_{ijk} B_{ijk}.
\]
All triples are ordered. The weight keeps the cost of a conflict between columns bounded even when it occurs in many triples.

\topic{The number of low scores}
For any set $S$ of classes of mass $s=\sum_{i\in S}a_i$,
\[
       \sum_{i\in S}a_i d_i\ge
           \sum_{i,j\in S}a_i a_jt_{ij}=s^2/2 .
\]
Consequently
\begin{equation}\label{C-low}
       \sum_{d_i\le t}a_i\le2t,\qquad
       \sum_i\frac{a_i}{(H+d_i)^2}=O(1/H)\quad(H\ge1).
\end{equation}
For the second estimate split at $H$ and then at successive doubles of $H$.

\topic{Dummies on distinct classes}
For $\mathcal T$ the contribution of dummies between different classes is $O(\rho)$. Given such a dummy oriented from the first position to the second, a cycle requires the second to beat the third. Sum over $k$ using $d_j/(1+d_j)\le1$, then apply \eqref{C-holes}. The reverse orientation and the other two pairs give the same bound. We postpone the case of repeated classes to Section~\jump{23}.

\unit{21}{Paying for a conflict between columns}
When all three columns are real and distinct, the labels $i,j,k$ are distinct. By Lemma~\ref{C-selection} some two selected conflicts have endpoints adjacent in $A'$. We show this contributes only $O(\rho)$ to $\mathcal E$.

Consider the sampled edges $ij$ and $jk$ and drop all restrictions on the third edge. For a point $z$ of a retained column let $O(z)$ be its opposite shore and $q_j(O)=q(O\cap V_j)$. By \eqref{C-cell},
\[
      q(O(z))\le2,\qquad q_j(O(z))\le2a_j(1+d_j).
\]
If $x,u$ are sampled for $i,j$ and $v,y$ for $j,k$, their probability times the triple mass is
\[
                         \frac{q_x q_u q_v q_y}{a_j}.
\]
The points $u,v$ cannot conflict as they belong to the same class.

\topic{The two outside endpoints}
For fixed $x,y$ with $A'_{xy}=1$, after summing over $u,v$ and the middle class, the weighted contribution is at most
\[
 q_x q_y\sum_j\frac{q_j(O(x))q_j(O(y))}{a_j(1+d_j)}
                         \le4 q_x q_y .
\]

\topic{One endpoint in the middle class}
For fixed $x,v$ with $A'_{xv}=1$, the middle class $j$ is fixed. Summing over $u,y$ and the last class costs at most
\[
       q_xq_v\frac{q_j(O(x))q(O(v))}{a_j(1+d_j)}
                        \le4 q_xq_v .
\]
The pair $u,y$ has the same bound by reversing the order. Summing against $A'$ and using \eqref{C-usable} handles all three choices of the shared position. Together with Section~\jump{20} this proves
\begin{equation}\label{C-tri}
        \mathcal E=O(\rho),\qquad \mathcal T\le O(\rho)+\mathcal T_{\rm rep},
\end{equation}
where $\mathcal T_{\rm rep}$ counts triples with at least two equal class labels.

\unit{22}{Edges directed towards much larger scores}
We need a related estimate when two edges point out of a specified class $i$. Its natural denominator is $1+d_i$, which can be far smaller than $1+\max(d_i,d_j,d_k)$. To compare them, put
\[
                  U=\sum_{i,j:\ d_j>8d_i}a_i a_jt_{ij}.
\]
We claim $U=O(1+\mathcal T)$.

Consider $d_j>8d_i$ and a win by $i$ over $j$. Among the classes beaten by $j$, count those that beat $i$ and have score at most $8d_j$. We have
\[
 \sum_{k:\ d_k\le8d_j}a_k t_{jk}t_{ki}
      \ge d_j-d_i-\sum_{k:\ d_k>8d_j}a_k t_{jk}
      \ge \tfrac78 d_j-U_j,
\]
where $U_j$ denotes the last sum. Indeed $1-t_{ki}=t_{ik}$. In particular $\sum_j a_j U_j=U$.

For $d_j\ge1$ each counted triangle has weight at least $1/(9d_j)$. Multiply by $a_i a_jt_{ij}$ and sum to obtain
\[
 9\mathcal T\ \ge\
 \frac78\sum_{\substack{d_j>8d_i\\d_j\ge1}}a_i a_j t_{ij}
     -\sum_{j:\ d_j\ge1}\frac{a_j U_j}{d_j}
                  \sum_{i:\ d_i<d_j/8}a_i t_{ij}.
\]
The last inner sum is at most $d_j/4$ by \eqref{C-low}. The terms of $U$ with $d_j<1$ cost at most four, since both classes belong to a set of mass at most two. We conclude
\[
                \tfrac78(U-4)\le9\mathcal T+U/4 .
\]
This proves the claim. The factor eight ensures that the error made by discarding even higher scores can be absorbed into the quantity being estimated.

\unit{23}{Repeated classes in cycles}
A pair of positions from class $i$ contributes a factor $a_i^2$. Simply adding these factors would cost a logarithm. Instead put
\[
   f_i=\sum_j a_j t_{ij}t_{ji},\qquad
   f_i^0=\sum_{j:\ d_j\le8d_i} a_j t_{ij}t_{ji}.
\]
The probability of a cycle on $i,i,j$ is $t_{ij}t_{ji}$, including $j=i$. Therefore
\[
             \mathcal T_{\rm rep}\le3\sum_i\frac{a_i^2 f_i}{1+d_i}.
\]
Since $f_i\le d_i$, the heavy classes cost at most $6\zeta$.

\topic{Two uncertain comparisons}
In the probability of $i$ beating $j$, $j$ beating $k$ and $k$ beating $i$, insert the factors $t_{ji}t_{ik}\le1$. Restrict both other scores to at most $8d_i$. Summing and using $t_{jk}+t_{kj}=1$ gives
\[
 \mathcal T\ge\sum_i\frac{a_i}{8(1+d_i)}
 \sum_{j,k:\ d_j,d_k\le8d_i}
   a_j a_k(t_{ij}t_{ji})(t_{ik}t_{ki})t_{jk}
 =\sum_i\frac{a_i(f_i^0)^2}{16(1+d_i)} .
\]
Also $0\le f_i-f_i^0\le U_i\le d_i$ in the notation of Section~\jump{22}, so
\[
       \sum_i\frac{a_i f_i^2}{1+d_i}\le32\mathcal T+2U .
\]
For the other classes Cauchy's inequality gives
\[
 \sum_{\rm not\ heavy}\frac{a_i^2 f_i}{1+d_i}
   \le(32\mathcal T+2U)^{1/2}
       \left(\sum_i\frac{4a_i}{(1+d_i)^3}\right)^{1/2}
   =O(\sqrt{1+\mathcal T})
\]
by \eqref{C-low} and Section~\jump{22}. Thus \eqref{C-tri} yields
$\mathcal T\le O(J)+O(\sqrt{1+\mathcal T})$, whence
\begin{equation}\label{C-cycle}
                  \mathcal T+U=O(J).
\end{equation}

\unit{24}{Two wins in different columns}
We have controlled directed cycles. To compare scores with class masses, we now ask how often a class can win twice using two different columns. For fixed $i$ let $E_i$ be the sum over $j,k$ with weights $a_j a_k$ of the probability that the first position beats the other two and all three edges use distinct real columns. By Sections~\jump{21}--\jump{23},
\begin{equation}\label{C-forkcost}
           \sum_i\frac{a_i E_i}{1+d_i}=O(J).
\end{equation}
Indeed for $d_j,d_k\le8d_i$ this costs at most $8\mathcal E$. For $d_j>8d_i$ keep only the two wins and sum the other win over $k$, using $d_i/(1+d_i)\le1$. The resulting contribution is at most $U$. The case $d_k>8d_i$ is identical.

\topic{Separating the largest cell}
Write $s_i=\sum_c u_{ic}$, $M_i=\max_c u_{ic}$ and $D_i=s_i-M_i$, with an empty maximum zero. We claim
\begin{equation}\label{C-split}
        s_i D_i\le 32 a_i^2 E_i+O(a_i J D_i).
\end{equation}
Suppose $D_i>0$. Partition the columns into two groups $P,Q$ with a largest cell in $P$, the mass in $P$ at least $s_i/4$ and that in $Q$ at least $D_i/2$. If $M_i\ge s_i/4$ take its column alone. Otherwise start there and add columns until reaching $s_i/4$, staying below $s_i/2$.

Write $b^P_{ij}=\sum_{c\in P}u_{ic}v_{jc}$ and similarly for $Q$. Count wins over $j$ through $P$ and over $k$ through $Q$. With weights $a_j a_k$ and the extra factor $a_i^2$ this gives
\[
         \sum_{j,k}b^P_{ij}b^Q_{ik}\ge s_iD_i/32
\]
since $y_c\ge1/2$. A third real column costs at most $a_i^2 E_i$. For a dummy on $jk$ with $j\ne k$, use $b^P_{ij}\le a_i a_j$, $b^Q_{ik}\le D_i a_k$ and \eqref{C-holes} to get $O(a_i D_i\rho)$. For $j=k$ use
\[
 \sum_j b^P_{ij}b^Q_{ij}\le a_i(\max_j a_j)\sum_j b^Q_{ij}
                    \le4a_i\sqrt J\, D_i .
\]

\unit{24a}{When the third edge repeats a column}
Suppose the win over $j$ uses $c\in P$ and the edge $jk$ also uses $c$. Then $j$ is on $Y_c$ and $k$ on $X_c$. The other orientation is impossible since the class $j$ cannot meet both shores. The contribution of this repetition in the units of Section~\jump{24} is
\[
          \sum_{j,k}u_{ic}v_{jc} b^Q_{ik}
                         \frac{v_{jc}u_{kc}}{a_j a_k}.
\]
For every column except the designated largest one, use $b^Q_{ik}\le a_i a_k$ and $v_{jc}\le a_j$. The result for that column is at most
\[
                a_i u_{ic} y_c x_c\le4a_i u_{ic}.
\]
The same argument works with $P,Q$ interchanged for a repetition of the win over $k$. The sum over all these columns is at most $4a_iD_i$.

For the designated largest column, the bound $v_{jc}/a_j\le a_i/M_i$ follows from $M_i v_{jc}\le a_i a_j$. Now use $b^Q_{ik}\le D_i a_k$. The cost for this one column is at most
\[
                  M_i (a_i/M_i) D_i y_c x_c\le4a_iD_i .
\]
This proves \eqref{C-split}.

The separation into two groups ensures that every error includes the mass $D_i$ outside the largest cell. In particular the diagonal dummy and a repetition of the largest column contribute nothing when this mass vanishes.

\unit{25}{Concentration of the first shores}
Normalise each first shore to mass one. Write
\[
 W_i=\sum_c u_{ic}/x_c,\qquad
 a_i d_i=\sum_c u_{ic}y_c+e_i+a_i^2/2,\qquad
 e_i=\tfrac12\sum_{j\ne i}a_i a_j m_{ij}.
\]
Then $W_i/2\le s_i\le2W_i$ and $\sum e_i=O(\rho)$. We prove
\begin{equation}\label{C-surplus}
                \sum_{i:\ W_i\ge1/2} D_i=O(J^3).
\end{equation}
Throughout this sum $s_i\ge1/4$. Fix a sufficiently large absolute constant $K\ge4$.

\topic{Large masses and missing pairs}
When $s_i\le K a_i J$ we have $a_i\ge1/(4KJ)$. The sum of $a_i^2$ over these classes is $O(J)$. Indeed the heavy classes cost at most $2\zeta$. All others have $d_i\le8KJ$ and $a_i\le2$, so use \eqref{C-low}. Since $s_i\le4s_i^2\le4K^2 a_i^2 J^2$, this case costs $O(J^3)$. Classes with $e_i>s_i$ cost $O(\rho)$.

\topic{Absorbing the repetitions}
Otherwise $s_i>K a_i J$ and $e_i\le s_i$. Since $a_i\le2\sqrt J$, we get
\[
                   a_i(1+d_i)\le 5s_i.
\]
Choose $K$ larger than twice the absolute constant in \eqref{C-split}. It follows that
\[
           D_i\le64 a_i^2 E_i/s_i\le320a_i E_i/(1+d_i).
\]
Now \eqref{C-forkcost} proves \eqref{C-surplus}.

One largest cell contributes at most one to $W_i$ and the rest contribute at most $2D_i$. Extend $W_i$ by zero on zero-weight classes. Since the sum of $W_i$ is the number of columns, $r-O(\rho)$,
\begin{equation}\label{C-both}
             \sum_i|1-W_i|=O(J^3).
\end{equation}

\unit{26}{Scores and reciprocal class masses}
Return to the positive-weight classes. Write $\pi_{ic}=u_{ic}/x_c$ and $\delta_c=(1-x_c y_c)_+$. By \eqref{C-usable},
\[
       \sum_c\delta_c^2\le
               2\sum_c\big((1-x_c)^2+4(1-y_c)^2\big)=O(\rho).
\]
We have $a_i d_i\ge\sum_c \pi_{ic}x_c y_c$. If $W_i\le1$ this implies
\[
            (1-a_id_i)_+\le1-W_i+\sum_c\pi_{ic}\delta_c .
\]
For $W_i>1$ replace $\pi_{ic}$ on the right by $\pi_{ic}/W_i$ and drop $1-W_i$, since scaling down the nonnegative terms in the lower bound is allowed. Squaring, using Cauchy's inequality for weights of sum at most one, and summing first in $i$ gives
\begin{equation}\label{C-reciprocal}
   \sum_i(1-a_i d_i)_+^2
       \le 2\sum_i(1-W_i)_++2\sum_c\delta_c^2
       =O(J^3).
\end{equation}
Here $\sum_i\pi_{ic}=1$ for each $c$.

The last bound uses \eqref{C-both}.

\topic{A second use of the heavy classes}
For $H\ge1$ we have
\[
 \sum_i\frac{a_i^2}{(H+d_i)^2}=O(J/H).
\]
Indeed the heavy classes contribute at most $2\zeta/H^2$. For the other classes use $a_i\le2$ and \eqref{C-low}. Therefore
\begin{equation}\label{C-loss}
 \begin{aligned}
 \sum_i\left(\frac{a_i}{H+d_i}-a_i^2\right)_+
   &\le\sum_i\frac{a_i}{H+d_i}(1-a_i d_i)_+\\
   &=O(J^2/\sqrt H)
 \end{aligned}
\end{equation}
by Cauchy's inequality and \eqref{C-reciprocal}. A power of $J$ will suffice for $H$ because changing this scale costs at most $\log H$ in the integral below.

\unit{27}{Ordering the scores}
The factor $1/2$ in the logarithmic term comes from the length of the score interval. In a transitive order with infinitesimal classes, the score at position $s$ would be $s$. We first bound the departure from this profile by counting cyclic triples. In Section~\jump{28} we integrate the reciprocal of the shifted score and compare it with $1/(H+s)$. The resulting logarithm is $\log F$, up to bounded errors, and $F=\sqrt{2r-g}$.

Place the classes as consecutive intervals of lengths $a_i$ in nondecreasing order of $d_i$ on $[0,F]$. Write $d(s)=d_i$ on interval $i$. We show
\begin{equation}\label{C-order}
          \int_0^F\frac{(d(s)-s)^2}{1+d(s)}\,\dd s
                               \le \mathcal T/3 .
\end{equation}

For any prefix of mass $m$, including a fraction of an interval, the internal scores have integral $m^2/2$ by symmetry. For a cut through an interval, the within-class win probability is $1/2$. Thus $\int_0^m(d(s)-s)\,\dd s\ge0$ with equality for $m=F$. Summation by parts against the nondecreasing step function $d/(1+d)$ gives
\[
          \int_0^F \frac{d(s)}{1+d(s)}(d(s)-s)\,\dd s\le0 .
\]
Since $(d-s)^2=s^2-d^2+2d(d-s)$, it suffices to bound the integral of $(s^2-d^2)/(1+d)$.

\topic{The second moment on a prefix}
Fix $t\ge0$. The set $S=\{i:d_i\le t\}$ gives a prefix of mass $m$. Write $d_i^S=\sum_{j\in S}a_jt_{ij}$. A tournament on three labelled positions has either a directed cycle or a unique winner beating both others. Independence of the three edge draws gives
\[
  m^3=3\sum_{i\in S}a_i(d_i^S)^2+
                           \sum_{i,j,k\in S}a_i a_j a_k C_{ijk}.
\]
This includes repeated indices. Since $d_i\ge d_i^S$,
\[
       \int_0^m (s^2-d(s)^2)\,\dd s
                         \le\tfrac13\sum_{i,j,k\in S}a_i a_j a_k C_{ijk}.
\]
Integrate against $(1+t)^{-2}\,\dd t$ from zero to infinity. The weight on the left is $1/(1+d(s))$ and that on each triple is $w_{ijk}$. This proves \eqref{C-order}.

\unit{28}{Closing the estimate}
For any $H\ge1$, \eqref{C-order} and Cauchy's inequality give
\[
 \begin{aligned}
 \left|\int_0^F\left(\frac1{H+d(s)}-\frac1{H+s}\right)\dd s\right|
 &\le \sqrt{\mathcal T/3}
    \left(\int_0^F\frac{1+d(s)}{(H+d(s))^2(H+s)^2}\,\dd s\right)^{1/2}\\
 &\le \frac{\sqrt{\mathcal T/3}}{H}.
 \end{aligned}
\]
Indeed $(1+d)/(H+d)^2\le1/H$ and $\int_0^\infty(H+s)^{-2}\,\dd s=1/H$. Hence by \eqref{C-cycle},
\[
             \sum_i\frac{a_i}{H+d_i}
                  \ge \log(1+F/H)-O(\sqrt J/H).
\]
The positive part of $a_i^2-a_i/(H+d_i)$ sums to at least $\zeta$, by $H\ge1$. Use \eqref{C-loss} for its negative part. Recalling $J=1+\rho+\zeta$ gives
\[
 \begin{aligned}
   g&=\rho+\sum_i a_i^2\\
    &\ge J-1+\log(1+F/H)-O(\sqrt J/H+J^2/\sqrt H).
 \end{aligned}
\]
Take $H=J^4$. Then
\[
                  g\ge\log F+J-4\log J-O(1).
\]
On the other hand, Section~\jump{2} gives $g\le\tfrac12\log r+O(1)$ and $F=\sqrt{2r-g}$. Thus $g\le\log F+O(1)$. Since $J-4\log J$ tends to infinity with $J$, this proves
\[
                   J=O(1),\qquad g=\tfrac12\log r+O(1).
\]
Now $p=1/(2r-g)$ gives the claimed expansion whenever $p\le p_r$. If $p>p_r$, the required lower bound follows from Section~\jump{2}. Taking the infimum and using the construction there proves Theorem~\ref{C-log}.\hfill$\square$

\clearpage
\parthead{29}{The limiting gap}
\unit{29}{A structural consequence}
The bounded error also restricts the shape of a system at or below the construction's conflict threshold. The measure in the statement is chosen as part of the conclusion.

\begin{corollary}\label{C-pure}
Suppose $p\le p_r$. There are nonnegative class weights $h_i$ of sum $L=1/p$, with
\[
        \sum_i h_i^2/L=\tfrac12\log r+O(1),
        \qquad \sum_{i\ne j}h_i h_j(p-D_{ij})=O(1).
\]
Set $q=\sum_i h_i\mu_i$. The conflict graph contains $r-O(1)$ vertex-disjoint complete bipartite subgraphs with shores $X_c,Y_c$. Each $X_c$ is contained in one class, different for different $c$. If $B_0$ denotes their union, then
\[
 \begin{aligned}
    q(V\setminus V(B_0))+q^\top(A-A_{B_0})q &=O(1),\\
    \sum_c\big((q(X_c)-1)^2+(q(Y_c)-1)^2\big)&=O(1).
 \end{aligned}
\]
\end{corollary}
\begin{proof}
Use $J=O(1)$ in Sections~\jump{13}--\jump{18}, including \eqref{C-budget}. The discarded mass in Section~\jump{18} and the omitted mass in \eqref{C-choice} are both $O(1)$.

For each positive-weight class with $|W_i-1|\le1/4$ and $D_i\le1/16$, designate a largest cell. By \eqref{C-surplus} and \eqref{C-both} all but $O(1)$ classes do so. Its normalised mass is at least $3/4-2D_i>1/2$, so designated cells are in distinct columns. The total normalised mass outside them is $O(1)$, since each designation has mass at least $1-|W_i-1|-2D_i$ and there are at most $r$ columns.

Discard undesignated columns. In the others restrict the first shore to its designated cell. The actual removed mass is $O(1)$ since all shore masses are at most two. The lost ordered edge mass is at most four times the removed mass. The sum of squared changes in shore masses is bounded as well. Apply \eqref{C-usable} to conclude.
\end{proof}

\unit{30}{The constant term and the exact question}
Write $P_r=1/q_r$ and $\Gamma_r=P_r-R_r^2$. Theorem~\ref{C-log} and the estimate for $R_r^2$ in Section~\jump{2} give $\Gamma_r=O(1)$ and Section~\jump{2} gives $\Gamma_r\ge0$.

\begin{theorem}\label{C-gap}
The sequence $\Gamma_r$ is nondecreasing. It has a finite limit $\Gamma$. For a constant $\gamma_N$ determined by the construction,
\[
 q_r=\frac1{2r}+\frac{\log r}{8r^2}
                 +\frac{\gamma_N-\Gamma}{4r^2}+o(r^{-2}).
\]
Equivalently, $1/q_r=2r-\tfrac12\log r+C+o(1)$ with $C=\Gamma-\gamma_N$. Nagy's exact conjecture at all orders is equivalent to $p_r-q_r=o(r^{-2})$.
\end{theorem}
\begin{proof}
Let $\Phi(u)>1$ solve $\Phi+1/\Phi=u+2$ for $u>0$. Take any system with no IT and maximum conflict probability $1/u$. Set $v=\Phi(u)$. Add one class with one point. Scale each old distribution by $1-1/v$ and put its remaining mass on a new point conflicting only with the added class. There is still no IT. The new maximum is $1/v$ since $(1-1/v)^2/u=1/v$. By continuity $P_{r+1}\ge\Phi(P_r)$. Since $R_{r+1}^2=\Phi(R_r^2)$ and $\Phi(u)-u=2-1/\Phi(u)$ increases, $\Gamma_{r+1}\ge\Gamma_r$.

By Section~\jump{2}, $1/R_j^2=1/(2j)+O(\log j/j^2)$. Hence
\[
 \gamma_N=\lim_{r\to\infty}(2r-R_r^2-\tfrac12\log r)
 =2+\lim_{r\to\infty}\left(\sum_{j=2}^r1/R_j^2-\tfrac12\log r\right)
\]
exists. Inverting $P_r=R_r^2+\Gamma_r$ proves the expansion. In fact
\[
            \lim_{r\to\infty}r^2(p_r-q_r)=\Gamma/4 .
\]
The limit vanishes precisely when every nonnegative $\Gamma_r$ vanishes. Thus equality at arbitrarily large orders forces equality at every order.
\end{proof}

\topic{An exact accounting of improvements over the recurrence}
The monotonicity argument also quantifies what a finite counterexample would imply. For $j\ge3$ put $\Delta_j=P_j-\Phi(P_{j-1})\ge0$, the improvement in reciprocal probability over a single extension. Write $u_j=\Phi(P_{j-1})$ and $v_j=R_j^2$. Subtracting the defining equations for $u_j,v_j$ gives
\[
 \Gamma_j=\Delta_j+A_j\Gamma_{j-1},\qquad
 A_j=(1-1/(u_jv_j))^{-1}.
\]
Here $u_j\ge v_j\ge j-1$, so
\[
 1\le\prod_{j=m+1}^{\infty}A_j
 \le\prod_{\ell=m}^{\infty}(1-\ell^{-2})^{-1}
 =\frac{m}{m-1}\qquad(m\ge2).
\]
Since $P_2=1$, iteration and monotone convergence give
\[
 \Gamma=\sum_{m\ge3}\Delta_m\prod_{j>m}A_j,\qquad
 \sum_{m\ge3}\Delta_m\le\Gamma\le\frac32\sum_{m\ge3}\Delta_m .
\]
In particular the contribution of all improvements after order $M$ lies between $\sum_{m>M}\Delta_m$ and $(1+1/M)\sum_{m>M}\Delta_m$. A strict improvement at any one order forces a positive limiting gap. We do not determine whether such an improvement exists.

\parthead{31}{Stability in the original measures}
\unit{31}{What one sequence of choices must achieve}
Fix $B\ge0$. We study systems satisfying
\begin{equation}\label{C-window}
             G\text{ has no IT},\qquad p\le p_r+B/r^2.
\end{equation}
Fix $0<\epsilon<1/2$. Constants may depend on $B,\epsilon$. The only use of $p\le p_r$ in the structural argument was $g\le\tfrac12\log r+O(1)$ in Section~\jump{28}. This follows from $L\ge R_r^2-O_B(1)$. In particular $F=\sqrt L$ satisfies $F/R_r=1+O_B(1/r)$.

A coupling in a class is a joint distribution of an original point and a template cell with the prescribed marginals. Couplings of different classes are sampled independently. The disagreement is the sum over ordered pairs of different classes of the probabilities that the two conflict indicators differ.

\topic{What is uniform in the theorem}
First fix the order and the chosen points. Stopping with $k$ classes left gives a system that depends only on this prefix of choices. In the construction itself, the surviving mass in each class would be $\sigma_k=R_k/R_r$. We compare the actual mass with this prediction before normalising. Only then do we couple the survivors to the smaller construction. Both the order and the chosen points must work for every stopping place. The coupling may depend on where we stop.

The theorem controls three errors. The first measures mass left unmatched to template cells. The second measures disagreement on conflicts. The third records deviations of the surviving masses from their predicted values. We add the errors before comparing different scales and bound the worst rescaled error in each dyadic range. This is stronger than a separate square-root estimate at every cut.

\Needspace{22\baselineskip}
\begin{theorem}\label{C-all}
For every $B\ge0$ and $0<\epsilon<1/2$ there are an integer $k_0\ge2$ and a constant $C>0$ with the following property. For every $r\ge k_0$ and every system satisfying \eqref{C-window}, there is an order $r,r-1,\ldots,1$ of the classes and a choice of mutually compatible points in classes $r$ down to $k_0+1$ such that the following conclusions hold simultaneously. For every $k_0\le k\le r$, keep in each class $j\le k$ the points compatible with the choices above $k$. Let $m_{jk}$ be their original mass and $\sigma_k=R_k/R_r$. Then
\[
  m_{jk}\ge(1-\epsilon)\sigma_k,\qquad
  \sum_{j\le k}\min\{1,|m_{jk}/\sigma_k-1|\}^2\le C.
\]
Normalise the surviving mass in each class to one. The remaining system has no IT. For each $k$ we can choose a coupling to the order-$k$ construction of Section~\jump{2} in the induced order $k,\ldots,1$. Under this coupling we can designate matched parts of total mass $k-E_k$ on which every template conflict is present in the surviving system. Write $D_k$ for the disagreement of this coupling and put
\[
       H_k=E_k+D_k+\sum_{j\le k}\min\{1,|m_{jk}/\sigma_k-1|\}.
\]
Then
\[
 \sum_{\ell\ge0}\ \max_{\substack{2^\ell\le k<2^{\ell+1}\\k_0\le k\le r}}
                         H_k^2/k\le C
\]
with empty maxima zero. In particular $H_k\le\sqrt{Ck}$ at every cut.
\end{theorem}

\lead{Proof of Theorem~\ref{C-all}.}
We first recover the sizes of the cores and labels from the tournament, keeping the score order until the exceptional classes are identified. In Section~\ref{group:37} we choose one point in each retained core. Section~\ref{group:42} keeps those choices fixed and compares all the resulting systems to the construction.

\unit{32}{Class sizes in the score order}
In Sections~\jump{32}--\jump{34} take the original tournament of Section~\jump{19}. Order the positive-weight classes by increasing $d_i$ and let $S_i=\sum_{j\le i}a_j$. For now omit zero-weight classes. By Section~\jump{28}, $\mathcal T+U=O(1)$.

\topic{The score scale}
On $[0,F]$ with the notation of Section~\jump{27},
\[
       1+d(s)\asymp1+s,\qquad
       \int_0^F\frac{(d(s)-s)^2}{1+d(s)}\,\dd s=O(1).
\]
Indeed $s\le2d(s)$ by \eqref{C-low}. If $d(s)>4s$, then on $[s,d(s)/2]$ the score is at least $d(s)$. For $d(s)\ge1$ the integral there is at least a fixed multiple of $d(s)^2$. Now use \eqref{C-order}.

\topic{Two-sided control}
We have
\[
       \sum_i a_i^4=O(1),\qquad
       \sum_i (a_i d_i-1)^2=O(1).
\]
For the first bound use $\sum_{\rm heavy} a_i^2=O(1)$ and $a_i\le2/(1+d_i)$ on the other classes, with \eqref{C-low}. For the second, Section~\jump{25} gives
\[
          a_i d_i=\sum_c \pi_{ic} x_c y_c+e_i+a_i^2/2
\]
where $\pi_{ic}=u_{ic}/x_c$. The last two terms have bounded square sum. By \eqref{C-both} the $W_i$ are bounded and $\sum|W_i-1|=O(1)$. Thus
\[
 \sum_i\left(\sum_c\pi_{ic}(x_c y_c-1)\right)^2
      \le(\max_i W_i)\sum_c(x_c y_c-1)^2=O(1)
\]
by \eqref{C-usable}. This proves the assertion. In particular $a_i(1+d_i)=O(1)$ uniformly.

\unit{33}{Comparison with the recurrence}
We claim
\begin{equation}\label{C-comparison}
    S_i=\sqrt{2i}+O(1),\qquad
    \sum_i(a_i R_i-1)^2=O(1),\qquad a_i=O(1/\sqrt i).
\end{equation}
Over the interval of class $i$ integrate $(d_i-S_i)^2\le2(d_i-s)^2+2a_i^2$. Multiplication by $a_i$ after integration and Section~\jump{32} show that $\sum a_i^2(d_i-S_i)^2=O(1)$. Hence $\sum(a_i S_i-1)^2=O(1)$. Put
\[
        v_i=2(a_iS_i-1)-a_i^2,\qquad
        S_i^2-2i=\sum_{j\le i}v_j .
\]
Here $\sum v_i^2=O(1)$. Cauchy's inequality gives the first estimate of \eqref{C-comparison}. Also $a_i S_i$ is bounded, giving the last.

For any real sequence $v_j$,
\[
 \sum_i\left(i^{-1}\sum_{j\le i}v_j\right)^2=O\left(\sum_j v_j^2\right).
\]
Indeed the numerator squared is at most $2\sqrt i\sum_{j\le i}\sqrt j\,v_j^2$ by Cauchy's inequality. Sum first over $i\ge j$. Since $R_i^2=2i+O(\log(2i))$, this bounds
\[
 \sum_{i\ge2}a_i^2(S_i-R_i)^2
 \le C\sum_{i\ge2}\frac{(\sum_{j\le i}v_j)^2+\log^2(2i)}{i^2}=O(1),
\]
proving \eqref{C-comparison}.

\topic{Moving a bounded number of classes}
After moving $O(1)$ classes to the beginning of the increasing order and inserting $O(1)$ additional exceptional classes there, every other index changes by $O(1)$. For these remaining classes the last two estimates in \eqref{C-comparison} persist, since $|R_{i+O(1)}-R_i|=O(1/\sqrt i)$ for large $i$. All constants in this observation may depend on the number moved.

\unit{34}{Errors in the direction of a pair}
For class $i$ put $M_i'=\sum_{j>i}a_j t_{ij}+\sum_{j<i}a_j t_{ji}$. We prove
\begin{equation}\label{C-back}
                   \sum_i(a_i M_i')^2=O(1).
\end{equation}
For $i<j$, the proof of Section~\jump{22} gives
\[
   d_j-d_i\le U_j+\sum_{d_k\le8d_j}a_k t_{jk}t_{ki}.
\]
Multiply by $a_i a_j t_{ij}/(1+d_j)$ and sum. The $U_j$ term costs at most $2U$ since $S_j\le2d_j$. The other term costs at most $8\mathcal T$.

On the ordered intervals write $t(s,z)=t_{ij}$ for $s$ in $i$, $z$ in $j$. Put
\[
 m(s)=\int_s^F t(s,z)\,\dd z+\int_0^s t(z,s)\,\dd z,\quad
 Q=\int_{s<z}t(s,z)\frac{z-s}{1+z}\,\dd s\,\dd z .
\]
We have $\int m(s)^2/(1+s)\,\dd s=O(Q)$. Indeed, at fixed $s$ the first integral in $m$ has mass $b\le d(s)=O(1+s)$. At least $b/2$ lies at distance $\ge b/2$, contributing at least $b^2/[4(1+s+b/2)]$ to the inner cost. For the second integral use the same argument with denominator $1+s$.

Expand $z-s$ as $d(z)-d(s)$ plus two errors. By Section~\jump{32} and the first paragraph the score difference costs $O(1)$, also for a cut within one interval where it vanishes. Thus
\[
 Q\le O(1)+\int_0^F\frac{m(s)|d(s)-s|}{1+s}\,\dd s
                   \le O(1)+O(\sqrt Q).
\]
Since $M_i'\le m(s)$ on interval $i$ and $a_i(1+s)=O(1)$ there, integration proves \eqref{C-back}.

\unit{35}{Keeping pure cores}
Use the very columns obtained in the proof of Corollary~\ref{C-pure} by restricting the first shores of the tournament in Section~\jump{19} to their designated cells. Thus the estimates for the original tournament still apply before restriction. Index the retained columns by their distinct core classes. Denote the first shore in class $i$ by $X_i$ and its opposite by $Y_i$. Call the first a core and $Y_i\cap V_j$ the label of $i$ in $j$. No point belongs to two cells. Use
\[
       x_i=q(X_i),\quad w_i=a_i/x_i,\qquad
                  \mu_i(X_i)=1/(Fw_i).
\]
Discard columns with $x_i<1/4$ or with $a_i R_i$ outside $[1/2,2]$ in the score order. We may discard any further bounded number in this section. Call owners of surviving columns regular and all other classes exceptional. Move the exceptional classes, including those of weight zero, to the start of the increasing order. There is at least one exceptional class. Indeed, the retained columns come from distinct edges of the matching in Lemma~\ref{C-selection}, which has at most $r-1$ edges. Hence class one is exceptional. All sums over regular classes use the new indices. By the bounded shifts, $a_i\asymp i^{-1/2}$ on regular classes.

Write $A_0$ for the matrix of the remaining joins, $A'=A-A_0$ and $U_0$ for the uncovered set. By Corollary~\ref{C-pure} and \eqref{C-comparison},
\begin{equation}\label{C-retained}
 q(U_0)+q^\top A'q+\sum_{i\ {\rm reg}}
         ((x_i-1)^2+(w_i R_i-1)^2)=O(1).
\end{equation}
Moreover with $\mu=\sum_i\mu_i$,
\[
    (\mu+q)(U_0)+(\mu+q)^\top A'(\mu+q)=O(1).
\]
Indeed $h_i=F a_i$ is bounded below on regular classes. For the sum $\nu$ of the exceptional original measures, $\mu\le Cq+\nu$, and $\nu^\top A(\mu+q)\le p(r+L)\nu(V)=O(1)$.

\topic{Pair capacities}
For regular owners put $b^0_{ij}=x_i q(Y_i\cap V_j)$, and otherwise set $b^0_{ij}=0$. Thus $0\le b^0_{ij}\le a_i a_j t_{ij}$ on positive classes. By \eqref{C-budget} and \eqref{C-retained},
\[
             \sum_{i\ne j}(a_i a_j-b^0_{ij}-b^0_{ji})=O(1).
\]

\unit{36}{The total cost of the cores}
In this section sum over regular classes only. Put $W=\sum_i w_i$. We need the signed bound
\begin{equation}\label{C-W}
             W=F+O(1),\qquad
        F-\sum_{i>k}w_i=\sqrt{2k}+O(\sqrt{\log(2k)}).
\end{equation}
An absolute sum of the individual errors need not give the first estimate.

For $i\ne j$ let $l_{ij}=b^0_{ij}/(a_i a_j)$. From Section~\jump{35} and $x_i\ge1/4$,
\[
       \sum_{i\ne j} w_i w_j (1-l_{ij}-l_{ji})=O(1).
\]
The mass identity for class $j$, multiplied by $F$, is
\[
          F=1/w_j+\sum_{i\ne j} w_i l_{ij}+F\mu_j(U_0).
\]
Multiplying by $w_j$ and adding gives
\[
     FW=r+\tfrac12(W^2-\sum_i w_i^2)+O(1),
\]
since $F w_j\mu_j(U_0)=q(U_0\cap V_j)/x_j$ and only $O(1)$ classes are exceptional. Also $\sum_i w_i^2=\sum_{i\ {\rm reg}}a_i^2+O(1)=g+O(1)$, by Cauchy's inequality on $a_i^2|x_i-1|$, Section~\jump{32} and $\rho=O(1)$. Consequently
\[
             (F-W)^2=F^2-2r+\sum_i w_i^2+O(1)=O(1).
\]
On the first $k$ indices \eqref{C-retained} gives
\[
 \sum_{i\le k,\ {\rm reg}} |w_i-1/R_i|=O(\sqrt{\log(2k)})
\]
since class one is exceptional. The remaining exceptional indices contribute only $O(1)$ to $\sum_{i=2}^k1/R_i=R_k$, which gives the second bound. In particular drawing one random point from each core above $k$ hits at most $(F-\sqrt{2k}+O(\sqrt{\log(2k)}))/F$ mass in expectation in any fixed exceptional class, by the pair bound.

\parthead{37}{Rounding and simultaneous choices}
\unit{37}{A rounding lemma for nonnegative costs}
We now choose one point from each of many cores. There are two obstacles. Many small losses can add up in an exceptional class, and a single conflict can spoil the whole selection. The lemma below controls the first problem in every outcome while leaving enough randomness to deal with the second in Section~\jump{41}.

\begin{lemma}\label{C-round}
For each of $n$ rows let $\pi_i$ be a probability distribution on a finite set of options. Each option carries a nonnegative vector of dimension $m$, with each coordinate having expectation at most $b$ in each row. There is a random selection of one option in each row with the following properties.
\begin{itemize}
\item In every outcome the vector sum is at most the sum of the original means plus $O_m(b\log^2(2n))$ in each coordinate.
\item Single option probabilities are at most $4$ times their original values. In two distinct rows the joint probability of any two options is at most $20$ times the product of their original values.
\end{itemize}
\end{lemma}
\begin{proof}
Take $m\ge1$, adding a zero coordinate if needed. Call an option light when all coordinates are at most $2mb$. The light options have probability at least half by Markov's inequality, also when $b=0$.

Independently in each row, decompose its law randomly into laws with the same vector mean on at most $m+1$ options, preserving the original law in expectation. This follows by decomposing the polytope with the mass and mean fixed into its vertices. More than $m+1$ positive entries allow a nontrivial two-sided perturbation.

Set $h=\lceil\log_2(4n(m+1))\rceil$ and $N=2^h$. Round probabilities down to multiples of $1/N$. Put the remaining mass on a fresh light option drawn from the original conditional law. This increases any total by at most $2mbn(m+1)/N$. The expected rounded law is bounded pointwise by $(1+2(m+1)/N)\pi_i$. This factor is at most $3/2$.

Represent the resulting laws by lists of $N$ tokens. We halve the lists in $h$ rounds. Some rows will be set aside and treated separately.

\unit{38}{Halving the lists}
In one round split each active list arbitrarily into two equal halves. Start each row at the half-and-half mixture and vary its mixing parameter in $[0,1]$. Stop when at most
\[
                     L_0=\lceil 10(m+1)^2(h+1)\rceil
\]
rows are fractional. Set those rows aside permanently. Every integral row keeps its chosen half.

At a step with $f>L_0$ fractional rows, take a uniformly random subset of $m+1$ of them. On these rows there is a nonzero direction preserving the $m$ sums of vector means. Travel to a random endpoint of the feasible line segment with probabilities giving mean displacement zero. At least one parameter becomes integral. Thus the current probability of a specified option is a martingale for the duration of this round.

\topic{Two specified rows}
Fix their option probabilities $x,y$ at the start of the round. Throughout the round they are bounded by $2x,2y$ since each half has twice the original density at most. The expected product can change at a step only through the product of the increments. Its conditional increase is at most
\[
                  4xy\frac{m(m+1)}{f(f-1)} .
\]
Indeed both rows must be selected. Every value of $f$ occurs at most once, so the final expected product is at most $xy(1+4m(m+1)/L_0)$. Setting probabilities to zero on rows set aside only decreases products.

Iterating, the joint probability of both specified options with neither row set aside is at most
\[
     (3/2)^2\exp(4hm(m+1)/L_0)\pi_i(u)\pi_j(v)
                          \le4\pi_i(u)\pi_j(v).
\]
The corresponding single probability is at most $(3/2)\pi_i(u)$.

After all rounds independently draw a fresh light option for every row set aside. Their number is at most $hL_0$. The deleted fractional contributions were nonnegative, so the resulting increase is at most $2mbhL_0$ in each coordinate. For a pair with just one fresh draw the bound is $3\pi_i(u)\pi_j(v)$ per choice of the fresh row. Two fresh draws cost a factor at most four. This proves the lemma.
\end{proof}

\unit{39}{Partitioning the choices}
We now specify all further discards in Section~\jump{35}. Begin with the regular cores there, before these extra discards. For each such $i$ let $\pi_i$ be $q$ conditioned on $X_i$. For $z\in X_i$ set
\[
             u_i(z)=q(N_{A'}(z)),
 \qquad c_{ij}=\Pr_{\pi_i\times\pi_j}(z_i\sim z_j)\quad(i\ne j),
\]
where $A'$ excludes the joins. There are no join edges between distinct cores. Define the residual load of core $i$ by
\[
             \tau_i=\Ef_{\pi_i}u_i+\sum_{j\ne i}\left(c_{ij}
       +\Ef_{\pi_j}q(N_{A'}(z_j)\cap V_i)\right).
\]
Since $x_i\ge1/4$, \eqref{C-retained} gives $\sum\tau_i\le C_0$ for a constant fixed before any further discards.

\topic{Small groups}
Choose a sufficiently small constant $\delta>0$ depending on $C_0,\epsilon$, and put $\eta=\delta^2/1000$. Discard every owner with $\tau_i>\eta$ and its column. Their number is at most $C_0/\eta$. For a retained owner the function $u_i$ is unchanged, because no point of its core belongs to another column. For each remaining regular class we have
\[
      \sum_{i\ne j}\Ef_{\pi_i} q(N_{A'}(z_i)\cap V_j)
                  \le \tau_j\le \eta .
\]
Use the final ordering of Section~\jump{35} with all exceptional classes first. Take $k_0$ larger than their number. For $r<k_0$ there are no conclusions concerning suffixes.

Partition each interval of indices $[s,2s)$, $s$ a power of two, into consecutive blocks of length at most $\lceil s^{3/4}\rceil$, using at most $2s^{1/4}$ blocks. Within each block pack the regular rows greedily into groups of total $\tau_i$ at most $2\eta$. Each completed group except the last has weight at least $\eta$. Thus the number of groups in the interval is $O(s^{1/4})$. They need not have the same size.

\unit{40}{Simultaneous protection of exceptional classes}
Independently in each group use Lemma~\ref{C-round} with an option $z$ in row $i$ carrying one coordinate per exceptional class $j$,
\[
                   F\mu_j(N_G(z)).
\]
Its expectation is at most $Fp/\mu_i(X_i)=w_i=O(1/\sqrt s)$ within the interval starting at $s$. Thus in every outcome the sum of each coordinate in each group exceeds the sum of the corresponding $w_i$ by at most $O(\log^2(2s)/\sqrt s)$. Over all groups this bound sums to
\[
                  O\left(\sum_{s=1,2,4,\ldots}
                           s^{-1/4}\log^2(2s)\right)=O(1).
\]
For a cut at $k$ include the whole block containing $k$, using nonnegativity. This overcounts the $w_i$ by at most $O(k^{1/4})$. By \eqref{C-W}, in every exceptional class the mass still available after choices above $k$ is at least
\[
  1-\frac{\sum_{i>k}w_i+O(1+k^{1/4})}{F}
        \ge\frac{\sqrt{2k}-O(k^{1/4}+\sqrt{\log(2k)})}{F}.
\]
In fact the available mass is at least $(1-\epsilon)\sigma_k$ uniformly for $r\ge k\ge k_0$ once $k_0$ is large enough. Indeed, dividing the lower bound by $\sigma_k=R_k/R_r$ gives
\[
 \frac{R_r}{F}\,\frac{\sqrt{2k}-O(k^{1/4}+\sqrt{\log(2k)})}{R_k}
       \ge 1-O_B(r^{-1})-O(k^{-1/4}).
\]
Here we used $F/R_r=1+O_B(1/r)$ from Section~\jump{31} and
$R_k=\sqrt{2k}+O(\log(2k)/\sqrt{k})$ from Section~\jump{2}. The implicit constants in the rounding estimates may also depend on $\epsilon$.

\topic{Local conditions on each group}
Reject a group outcome if two of its choices conflict or if $\sum u_i(z_i)>\delta$ in that group. By the marginal bounds of Lemma~\ref{C-round} the rejection probability is at most
\[
                     40\eta+8\eta/\delta<1/2 .
\]
Condition each group separately on acceptance. The groups remain independent and single option probabilities are bounded by $8\pi_i$. The bound on exceptional losses holds throughout these conditionings. We must still avoid conflicts across groups and prevent a regular core from losing most of its mass.

\unit{41}{Compatible choices with small total losses}
For two groups $P,Q$ let $E_{PQ}$ be the event of a conflict between their choices. The sum of incident probabilities for any one group is at most $128\eta$, by independence and the $8\pi_i$ bound.

We give the short Lov\'asz local lemma argument needed here. Given avoidance of any subfamily of other events, the conditional probability of an event is at most twice its original probability. Induct on the size of the conditioning family. First condition only on nonincident events, which are jointly independent of the event under consideration. By induction and the union bound the remaining avoidance has conditional probability at least $1-512\eta>1/2$ if any incident events remain. This proves the assertion and positivity of all avoidances by successive conditioning. The same argument shows that, conditional on avoiding all conflicts, the expectation of any nonnegative function of at most two groups increases by a factor at most two.

\topic{Protecting all regular classes}
For group $P$ and regular $j$ put
\[
       Z_{Pj}=\sum_{i\in P} q(N_{A'}(z_i)\cap V_j),\qquad
       Z_j=\sum_P Z_{Pj}.
\]
Before the last conditioning, $0\le Z_{Pj}\le\delta$, $\sum_P\Ef Z_{Pj}\le16\eta$ and $\sum_j\Ef Z_j\le8C_0$. Independence gives
\[
        \Ef\sum_j Z_j^2\le
             \sum_j(\delta \Ef Z_j+(\Ef Z_j)^2)
                       \le8C_0(\delta+16\eta).
\]
The same upper bound times two holds after conditioning, by expanding into terms involving at most two groups. The expected sum of all $u_i$ is then at most $16C_0$. Taking $\delta$ sufficiently small, Markov's inequality gives compatible choices satisfying
\begin{equation}\label{C-protection}
         \max_j Z_j<\epsilon/32,\qquad \sum_i u_i(z_i)\le64(1+C_0).
\end{equation}
Fix these choices. The first bound concerns whole regular classes. The second covers all residual losses, including those in exceptional classes.

\parthead{42}{Couplings across scales}
\unit{42}{A common comparison at every cut}
Keep the order and all choices from the preceding sections fixed. Moving the cut changes which labels are blocked and where the sums over surviving labels end. The error arrays below work for all cuts at once.

For regular $j\le k$ compare the remaining points with the order-$r$ template restricted to its cells of index at most $k$. Work in $q$ units in class $j$. The target core has mass $a_j F R_j/R_r$, and a target label of $i$, $j<i\le k$, has mass $a_j F/(R_r R_i)$.

Each actual cell keeps its name. Treat points in $U_0$ and labels of $i<j$ as unwanted. All labels with $i>k$ are blocked. Let $L_{jk}$ be the sum of the absolute differences in the named masses plus the surviving unwanted mass. We claim that there are nonnegative arrays with
\begin{equation}\label{C-cellerr}
 \sum_j b_j^2+\sum_i f_i^2=O(1),\qquad
 L_{jk}\le b_j+C a_j\sum_{j<i\le k} f_i/\sqrt i .
\end{equation}
All indices of these arrays are regular.

\topic{Errors independent of the cut}
Include in $b_j$ the core discrepancy $|x_j-a_j F R_j/R_r|$. Its square sum is bounded by \eqref{C-retained} and \eqref{C-comparison}. Include the uncovered mass in class $j$ and all its residual hits from \eqref{C-protection}, measured by adding the masses of the residual neighbourhoods there. These terms even have bounded sum.

Before residual hits the label of $i$ in $j$ has mass $b^0_{ij}/x_i$. Include in $b_j$ the sum over regular $i\ne j$ of
\[
             \frac{|b^0_{ij}-a_i a_j\,1_{i>j}|}{x_i}.
\]
This has bounded square sum over $j$. Indeed replacing $b^0_{ij}$ by $a_i a_j t_{ij}$ costs bounded total by Section~\jump{35}. The remaining sum is at most $4a_j M_j'$ using the original score order, since the relative order of regular classes has not changed. Apply \eqref{C-back}.

Finally put $f_i=|w_i R_i-F/R_r|$. It has bounded square sum by \eqref{C-retained}. The remaining label error is $a_j f_i/R_i$ for $j<i\le k$, which proves \eqref{C-cellerr}.

\unit{43}{Survival and normalisation}
Divide \eqref{C-cellerr} by the target class mass $a_j F\sigma_k$ in $q$ units. Since $a_j\asymp 1/\sqrt j$ and $F\sigma_k\asymp\sqrt k$, the quotient is at most
\[
       z_{jk}=C\left(\sqrt{j/k}\, b_j+
              k^{-1/2}\sum_{j<i\le k} f_i/\sqrt i\right).
\]
In particular $|m_{jk}/\sigma_k-1|\le z_{jk}$. We have
\[
                 \sum_{j\le k,\ {\rm reg}}z_{jk}^2=O(1).
\]
Indeed, by the Cauchy--Schwarz inequality, the square of the inner sum is at most $C\log(k/j)$. Summing uses $\sum_{j\le k}\log(k/j)\le k$. The exceptional classes contribute $O(1)$ to the capped sum.

\topic{A uniform lower bound}
In class $j$ each label of $i>k$ costs at most $p/\mu_i(X_i)=w_i/F$ since its join is complete. Other hits cost at most $Z_j/(F a_j)$ by \eqref{C-protection}. The old index of $j$ is at most $j$ after moving exceptions to the start, so $a_j R_k\ge1/2$. Thus
\[
  \frac{m_{jk}}{\sigma_k}\ge
  \frac{R_r}{F}\left(\frac{F-\sum_{i>k}w_i}{R_k}
                       -\frac{Z_j}{a_j R_k}\right)\ge1-\epsilon
\]
by \eqref{C-W} for large $k_0$. For the exceptional classes the uniform estimate in Section~\jump{40} gives $m_{jk}/\sigma_k\ge1-\epsilon$ for the same cuts, increasing $k_0$ if necessary. An IT after normalisation would extend to an original IT.

\topic{Coupling the cells}
Match the smaller of the two masses in each named cell before normalisation. Divide this common submeasure by the larger total mass, in the same units. This gives a common submeasure of the two normalised laws, with missing probability at most $z_{jk}$ since the absolute cell error bounds the loss from either total. The normalised target is exactly the order-$k$ construction by telescoping. Complete the coupling arbitrarily, counting each exceptional class as wholly unmatched. The joins in the actual graph contain every template conflict on the matched parts. Hence
\[
                 E_k\le O(1)+\sum_{j\le k,\ {\rm reg}}z_{jk}.
\]

\unit{44}{Conflict disagreement across scales}
The total template neighbourhood mass of any cell is at most one. For a label it is the core mass. For a core it is $(i-1)/(R_i R_k)\le1$, since $R_i^2\ge i-1$. Thus the ordered mass of missing template conflicts is at most $2E_k$. The total conflict mass after normalisation exceeds the template total by at most
\[
 \sum_{j\ne t\le k}\left(\frac{p}{m_{jk}m_{tk}}-p_k\right)_+
           \le O\left(1+\sum_{j\le k,\ {\rm reg}} z_{jk}\right).
\]
Indeed $p\le p_r(1+O(1/r))$, $p_r=p_k\sigma_k^2$, all $\sigma_k/m_{jk}$ are bounded and their positive excesses over one are at most a constant times the capped errors. Use $kp_k=O(1)$ and $k\le r$. Adding twice the missing mass bounds $D_k$.

\topic{Summing over scales}
Extend $b_i,f_i$ by zero on exceptional classes. By exchanging sums,
\[
  \frac{H_k}{\sqrt k}\le C\left(k^{-1/2}
                  +\frac1k\sum_{i\le k}\sqrt i\,(b_i+f_i)\right).
\]
For $I_h=[2^h,2^{h+1})$ put $A_h=(\sum_{i\in I_h}(b_i+f_i)^2)^{1/2}$. If $k\in I_\ell$, the sum divided by $k$ is at most $2\sum_{h\le\ell}2^{h-\ell}A_h$ by Cauchy's inequality within each block. Its square is bounded by $8\sum_{h\le\ell}2^{h-\ell}A_h^2$. Summing in $\ell$ and using \eqref{C-cellerr} proves Theorem~\ref{C-all}.\hfill$\square$

For any $\alpha>0$ the number of dyadic intervals containing a cut with $H_k>\alpha\sqrt k$ is $O_{B,\epsilon}(\alpha^{-2})$. The statement does not force a prescribed individual cut to avoid this exceptional set.

\parthead{45}{Sharpness and scope}
\unit{45}{Why square-root disagreement is possible}
\begin{theorem}\label{C-sharp}
Let $4\le m\le\sqrt r$ be an integer and $r$ sufficiently large. There are systems with no IT for which
\[
         p-p_r\asymp m^2/r^3
\]
and every order and coupling to the construction of Section~\jump{2} has disagreement at least $c m$ for an absolute $c>0$. In particular the full-size bound of Theorem~\ref{C-all} has optimal order for every fixed $B>0$.
\end{theorem}
\begin{proof}
Take $t=\lfloor r/(2m)\rfloor$ and $s=r-tm$. Start with the order-$s$ construction, multiplying each measure by $S=R_s$. Thus all classes have mass $S$ and every pair has conflict mass one. Extend by $t$ blocks of $m$ classes each. Fix $z=1-32m/r$. At a step with current mass $S$ solve
\[
       b=S+\frac{m-(m-1)z/2}{b},\qquad S'=S+m/b
\]
for the positive root. Each new class has a core of mass $b$ and a label of mass $z/(2b)$ for each other new class. To every older class add a label of mass $1/b$ for each new class. The common mass is now $S'$.

Join each new core to all labels bearing its name. Between two new classes also make two internal labels conflict if either names the class of the other. Add no other conflicts. Choices in new classes avoiding conflicts must all be cores. Indeed a chosen internal label rules out both the core and all internal labels of the class it names. Hence none of the new labels in older classes can be used and there is still no IT.

Older pairs keep their conflict mass and old-new pairs have mass one. Between two new classes it is
\[
              z+(2m-3)z^2/(4b^2)\le1
\]
since $b^2\ge S^2\ge s-1\ge r/3$. Here $2m-3$ counts the union of one row and one column of the internal label pairs. Replace $S$ by $S'$ after the step. At the end write $F_*=S$ and normalise every class. Thus $p=1/F_*^2$.

\unit{46}{The price of a block}
The squared mass increment in a block is
\[
              (S')^2-S^2=2m-\frac{m+m(m-1)(1-z)}{b^2}.
\]
In particular $r/3\le S^2\le b^2\le(S')^2\le2r$. Compare this step with $m$ successive one-class extensions from the same $S$. Write $U_j=\Phi^j(S^2)$ for their squared masses, using Section~\jump{30}. Then
\[
 U_m-(S')^2=\frac{m(m-1)(1-z)}{b^2}
                 +\sum_{j=1}^m(1/b^2-1/U_j).
\]
Both $U_j$ and $b^2$ lie in $[S^2,S^2+2m]$, so the sum has absolute value at most $18m^2/r^2$. The first term is between $16m^2(m-1)/r^2$ and $96m^3/r^2$. Hence the difference is positive and of order $m^3/r^2$, uniformly for $m\ge4$. Since $\Phi'(u)=1/(1-\Phi(u)^{-2})$ lies between one and $1+O(r^{-2})$ for $u\ge r/3$, accumulated differences grow by a factor at most $(1+O(r^{-2}))^r$. Summing the $t$ differences gives $R_r^2-F_*^2\asymp m^2/r$, as required.

\topic{A discrepancy that no permutation removes}
In each pair of classes from the same new block the template conflict has a definite direction, say core in $i$ against label in $j$. Consider the reverse conflict in our system, the internal label naming $j$ in $i$ against the core in $j$. In class $i$ take the actual label naming $j$, of mass $z/(2bF_*)\ge c_1/r$. In class $j$ take the actual core, of mass at least $1/\sqrt6$, and exclude the part coupled to the template label naming $i$. The excluded mass is at most $1/R_r$. The two independent events force an actual conflict and no template conflict, so disagreement on this pair is at least
\[
             \frac{z}{2bF_*}\left(\frac1{\sqrt6}-\frac1{R_r}\right)\ge c_2/r.
\]

There are $t\binom m2\asymp rm$ such pairs. For fixed $B>0$ choose $m=\lfloor c_B\sqrt r\rfloor$ with $c_B>0$ sufficiently small. This proves the theorem.
\end{proof}

\unit{47}{Scope and related work}
Section~\jump{30} proves existence of a constant term. Identifying it with the construction would settle the exact conjecture. The stability result allows exceptional classes, even arbitrarily close to the threshold. The lower bound in Theorem~\ref{C-sharp} has $p>p_r$ and does not address the size of the error at $B=0$. In Theorem~\ref{C-all} we choose the rounding parameters before fixing the final cutoff $k_0$ and the error constant. We do not optimise their dependence on $B$ and $\epsilon$.

Throughout this paper the graph records conflicts. The target graph in the terminology of \cite{CN} is the complete graph. The classes can have different sizes and carry arbitrary positive probabilities. For the infimum in Section~\jump{1} one can equivalently take uniform classes by approximating the probabilities by positive rational numbers and replacing a point by identical copies.

The filling argument is included for completeness. For related topological methods see \cite{T}. Haxell and Wdowinski \cite{HW} obtain bicliques under maximum degree and independence complex hypotheses. We use pair probabilities and require an additional restriction involving three columns. The prefix inequalities in Section~\jump{27} are the weighted form of the elementary score inequalities for tournaments. For concentration in iterated rounding see \cite{B}. Lemma~\ref{C-round} uses only elementary rounding and controls individual pair probabilities.

\topic{Acknowledgements and use of AI}
The author used OpenAI ChatGPT and Codex for mathematical exploration, development and checking of arguments, programming, drafting and revision. Google Antigravity provided feedback on the exposition, the selection arguments, an earlier explicit bound and the stability theorem. The author reviewed and checked the manuscript and takes full responsibility for its contents. The proofs require no computer enumeration.

\Needspace{11\baselineskip}
\pdfbookmark[0]{References}{references}

\end{document}